\documentclass[11pt,a4paper]{article}
\usepackage[T1]{fontenc}
\usepackage{lmodern}
\usepackage[margin=28mm]{geometry}
\usepackage{amsmath,amssymb,amsthm,mathtools}
\usepackage{needspace}
\usepackage[hidelinks]{hyperref}
\hypersetup{pdftitle={The critical exponent for stable cylindrical solutions of the Lane-Emden equation on the Heisenberg group},pdfkeywords={Heisenberg group, Lane-Emden equation, stable solution, cylindrical symmetry, Joseph-Lundgren exponent}}
\allowdisplaybreaks[1]
\numberwithin{equation}{section}
\newtheorem{theorem}{Theorem}[section]
\newtheorem{proposition}[theorem]{Proposition}
\newtheorem{lemma}[theorem]{Lemma}
\newtheorem{corollary}[theorem]{Corollary}
\theoremstyle{definition}

\theoremstyle{remark}
\newtheorem{remark}[theorem]{Remark}
\newcommand{\HH}{\mathbb H}
\newcommand{\RR}{\mathbb R}
\newcommand{\grad}{\nabla_H}
\newcommand{\lap}{\Delta_H}
\newcommand{\dd}{\,d}

\newcommand{\cK}{\mathcal K}

\newcommand{\loc}{\mathrm{loc}}

\newcommand{\JL}{p_{\mathrm{JL}}}
\title{The critical exponent for stable cylindrical solutions of the Lane--Emden equation on the Heisenberg group}
\author{Rongzhen Shi}
\date{}
\makeatletter
\hypersetup{pdfauthor={\@author}}
\renewcommand{\maketitle}{%
  \begin{center}
    \vspace*{0.4em}{\LARGE\@title\par}
    \vspace{0.8em}{\large\@author\par}
    \vspace{0.35em}{\small School of Mathematical Sciences, Beijing Normal University, Beijing, 100875, China.\par}
    {\small\href{mailto:rongzhenshi@mail.bnu.edu.cn}{\texttt{rongzhenshi@mail.bnu.edu.cn}}\par}
  \end{center}\vspace{0.15em}}
\makeatother
\begin{document}
\maketitle

\begin{abstract}
We identify a new critical exponent \(p^*(n)\) for stable cylindrical
entire solutions of the Lane--Emden equation \(-\lap u=|u|^{p-1}u\)
on the Heisenberg group \(\HH^n\) of homogeneous dimension \(Q\).
For \(1<p<p^*(n)\), every such solution is identically zero, whereas
for \(p\ge p^*(n)\), a positive one exists. This exponent satisfies
\[
 \JL(Q)<p^*(n)<\JL(Q-2),
\]
where \(\JL(d)\) denotes the Joseph--Lundgren exponent in dimension \(d\).
For \(\JL(Q)\le p<\JL(Q-2)\), we use blow-down and recovery to reduce
the existence problem to the stability of homogeneous solutions.
Each such solution is completely determined by its angular profile.
Among the infinitely many positive regular profiles at each such \(p\),
we single out the unique profile \(\Phi_p\) for which the corresponding
solution is even in the central variable \(t\) and strictly decreasing
for \(t>0\) off the central axis.
By spectral comparison, we show that \(\pm\Phi_p\) are the only
maximizers of the first stability eigenvalue over all nonzero regular
profiles. This maximum increases strictly with \(p\) and vanishes
at \(p^*(n)\). Moreover, at \(p=p^*(n)\), every nontrivial stable
cylindrical entire solution has a unique blow-down with profile
\(\pm\Phi_p\).
\end{abstract}

\section{Introduction}

For the classical Lane--Emden equation
\[
 -\Delta v=|v|^{p-1}v\qquad\text{in }\RR^D,\qquad D\ge3,\quad p>1,
\]
the existence of nontrivial stable entire solutions depends on the
exponent \(p\) in the nonlinear term. The threshold is the
well-known Joseph--Lundgren exponent
\[
 \JL(D)=
 \begin{cases}
  +\infty,&D\le10,\\[2mm]
  \displaystyle 1+\frac{4}{D-4-2\sqrt{D-1}},&D\ge11,
 \end{cases}
\]
which was first identified by Joseph and Lundgren~\cite{JL} in their
extensive analysis of radial solutions to nonlinear Dirichlet problems
in a ball.
Subsequently, Farina~\cite[Theorem~1]{Farina} showed that this exponent also governs the existence of nontrivial stable entire solutions in \(\mathbb R^D\). More precisely, every stable entire solution is identically zero for \(1<p<p_{\rm JL}(D)\), whereas a positive stable radial entire solution exists for \(p\ge p_{\rm JL}(D)\).

In this paper, we investigate the corresponding problem on the Heisenberg
group \(\HH^n\) of homogeneous dimension \(Q=2n+2\). More precisely,
we consider the Lane--Emden equation
\begin{equation}\label{eq:problem}
 -\lap u=|u|^{p-1}u\qquad\text{in }\HH^n,\qquad p>1,
\end{equation}
where \(\lap\) denotes the sub-Laplacian on \(\HH^n\).
A \(C^2\) solution
\(u\) in an open set \(\Omega\subseteq\HH^n\) is said to be \emph{stable}
if
\begin{equation}\label{eq:stability}
 p\int_\Omega |u|^{p-1}\varphi^2\dd\xi
 \le\int_\Omega|\grad\varphi|^2\dd\xi
 \qquad\text{for all }\varphi\in C_c^\infty(\Omega).
\end{equation}
By density, the stability inequality~\eqref{eq:stability} extends to all
\(\varphi\in C_c^1(\Omega)\).

For \(1<p<\JL(Q)\), a stability argument in the spirit of
Farina~\cite{Farina} reveals a similar picture on \(\HH^n\).
The estimates of Chen and Liao~\cite{CL} imply that every stable
cylindrical entire solution of \eqref{eq:problem} is identically
zero, and we observe that this conclusion in fact holds without
any symmetry assumption.
In particular, since \(\JL(Q)=+\infty\) for \(n\le4\),
no nontrivial stable entire solution exists in these dimensions
for any \(p>1\).

For \(n\ge5\), however, the picture changes.
In this case, \(\JL(Q)<+\infty\), and the preceding
nonexistence result gives the necessary condition
\[
 p\ge\JL(Q).
\]
In the Euclidean case, Farina~\cite{Farina} showed that the
corresponding condition is sufficient by establishing the
existence of positive stable radial entire solutions.
This result also yields a partial answer to the existence
problem on \(\HH^n\).

Indeed, writing \(\xi=(z,t)\in\RR^{2n}\times\RR\),
we consider solutions \(u(z,t)=v(z)\) independent of
the central variable \(t\).
For such solutions, equation~\eqref{eq:problem} reduces to
the classical Lane--Emden equation
\[
 -\Delta_z v=|v|^{p-1}v\qquad\text{in }\RR^{2n}.
\]
Moreover, \(u\) is stable on \(\HH^n\) if and only if
\(v\) is stable in \(\RR^{2n}\)
(see Lemma~\ref{lem:horizontal} below).
It follows from Farina's theorem that \eqref{eq:problem} admits
a nontrivial stable entire solution independent of \(t\)
if and only if
\[
 p\ge\JL(2n)=\JL(Q-2).
\]
In this range, \(v\) can be chosen to be positive and radially
symmetric. Since \(2n<Q\), we have \(\JL(Q)<\JL(Q-2)\), with
\(\JL(Q-2)=+\infty\) when \(n=5\). The remaining range is therefore
\begin{equation}\label{eq:two-exponents}
 \JL(Q)\le p<\JL(Q-2).
\end{equation}
Any nontrivial stable entire solution in this range necessarily
depends on \(t\).

In this paper, we address the existence problem under the additional assumption of cylindrical symmetry. More precisely, we require that
\[
u(z,t)=U(|z|,t).
\]
The symmetry assumption applies only to the solution. We require \eqref{eq:stability} for all compactly supported smooth perturbations.
Like radial symmetry in Euclidean space, cylindrical symmetry arises naturally in variational problems on the Heisenberg group. A classical example is the standard Jerison–Lee bubble
\[
c\bigl((1+|z|^2)^2+16t^2\bigr)^{-(Q-2)/4},
\qquad c>0,
\]
which is an extremal for the sharp Sobolev inequality on \(\mathbb H^n\)~\cite[Corollary~C]{JerisonLee}.

Our first main result identifies the critical exponent for the
existence of nontrivial stable cylindrical entire solutions
of \eqref{eq:problem}.

\begin{theorem}\label{thm:interval}
For every \(n\ge5\), there exists an exponent \(p^*(n)\) satisfying
\begin{equation}\label{eq:interval}
 \JL(Q)<p^*(n)<\JL(Q-2)
\end{equation}
with the following properties.
\begin{list}{}{\setlength{\leftmargin}{2em}}
\item[\textup{(i)}] If \(1<p<p^*(n)\), every stable cylindrical entire
solution of \eqref{eq:problem} is identically zero.
\item[\textup{(ii)}] If \(p\ge p^*(n)\), equation~\eqref{eq:problem}
admits a positive stable cylindrical entire solution.
\end{list}
\end{theorem}

In Euclidean space, the Joseph--Lundgren exponent reflects
the interplay between scaling and stability.
On \(\HH^n\), the natural dilations are anisotropic,
and the stability of a homogeneous solution also depends
on its angular profile.
The strict lower bound in \eqref{eq:interval} reflects the
additional energy cost of angular variation, whereas the
strict upper bound highlights the additional freedom
to vary in the central direction.

To understand how these two effects influence stability,
we turn to homogeneous solutions of \eqref{eq:problem}.
Let
\[
 \alpha=\frac{2}{p-1},\qquad \rho=(|z|^4+16t^2)^{1/4}.
\]
The rescaling
\[
 u_L(\xi)=L^\alpha u(\delta_L\xi),\qquad
 \delta_L(z,t)=(Lz,L^2t),\qquad L>0,
\]
preserves both equation~\eqref{eq:problem} and the stability
inequality~\eqref{eq:stability}.
A nontrivial cylindrical solution \(S\) of \eqref{eq:problem}
in \(\HH^n\setminus\{0\}\) is called \emph{homogeneous} if
\[
 S(\delta_L\xi)=L^{-\alpha}S(\xi)
 \qquad\text{for all }L>0.
\]

Central to our analysis is the following result relating stable
cylindrical entire solutions to stable homogeneous solutions
through blow-down and recovery.

\begin{proposition}[Stable entire solutions and homogeneous solutions]\label{prop:profiles}
Let \(n\ge5\) and \mbox{\(\JL(Q)\le p<\JL(Q-2)\)}. The following assertions hold.
\begin{list}{}{\setlength{\leftmargin}{2em}}
\item[\textup{(i)}] \textup{Blow-down.}
Let \(u\) be a nontrivial stable cylindrical entire solution of
\eqref{eq:problem}. For every sequence \(L_j\to\infty\), there exist
a subsequence \((L_{j_k})\) and a stable homogeneous solution \(S\)
such that
\[
 u_{L_{j_k}}\longrightarrow S
 \quad\text{strongly in }L^{p+1}_{\loc}(\HH^n)\cap HW^{1,2}_{\loc}(\HH^n).
\]
If \(u>0\), then \(S>0\).
\item[\textup{(ii)}] \textup{Recovery.}
For every positive stable homogeneous solution \(S\), there exists
a positive stable cylindrical entire solution \(u\) of
\eqref{eq:problem} satisfying
\[
 u\le S\qquad\text{in }\HH^n\setminus\{0\}.
\]
\item[\textup{(iii)}] \textup{Realization.}
For every pair \((u,S)\) as in \textup{(ii)},
\[
 u_L\longrightarrow S
 \quad\text{strongly in }L^{p+1}_{\loc}(\HH^n)\cap HW^{1,2}_{\loc}(\HH^n)
 \quad\text{as }L\to\infty.
\]
\end{list}
\end{proposition}

For a general nontrivial stable cylindrical entire solution, part~\textup{(i)} yields a stable homogeneous solution with no prescribed sign, whereas part~\textup{(ii)} requires a positive one.

For fixed \(p\), the degree of homogeneity is determined by
the scaling of the equation.
Thus, a homogeneous solution \(S\) is completely determined
by its restriction to the unit gauge sphere \(\rho=1\),
which we call its \emph{angular profile}.
By cylindrical symmetry, this profile depends on a single
angle \(\theta\), and we may write
\begin{equation}\label{eq:homogeneous}
 S=S_\Phi=\rho^{-\alpha}\Phi(\theta),\qquad
 s=\sin\theta=\frac{|z|^2}{\rho^2},\quad
 \cos\theta=\frac{4t}{\rho^2},
\end{equation}
where \(0\le\theta\le\pi\).
A profile \(\Phi\) is called \emph{regular} if
\(\Phi\in C^1([0,\pi])\).
Such a profile is called \emph{stable} if \(S_\Phi\) is stable
in \(\HH^n\setminus\{0\}\) in the sense of \eqref{eq:stability}.

Substituting \eqref{eq:homogeneous} into \eqref{eq:problem},
we obtain the angular equation
\begin{equation}\label{eq:profile}
 -4(s^n\Phi_\theta)_\theta+\alpha(Q-2-\alpha)s^n\Phi
 =s^{n-1}|\Phi|^{p-1}\Phi,\qquad 0<\theta<\pi.
\end{equation}
As we shall see, every nonzero bounded solution of
\eqref{eq:profile} extends to a regular profile.

For a regular profile \(\Phi\), we define the \emph{first stability
eigenvalue} \(\lambda_\Phi\) by
\begin{equation}\label{eq:lambda}
 4\lambda_\Phi=\inf_{0\ne\phi\in C_c^\infty(0,\pi)}
 \frac{\displaystyle\int_0^\pi s^n
 \left[4\phi_\theta^2+\left(\frac{(Q-2)^2}{4}
              -\frac{p|\Phi|^{p-1}}{s}\right)\phi^2\right]\dd\theta}
 {\displaystyle\int_0^\pi s^n\phi^2\dd\theta}.
\end{equation}
We will show that
\[
 \Phi\text{ is stable}\quad\Longleftrightarrow\quad\lambda_\Phi\ge0.
\]
In \eqref{eq:lambda}, the sharp radial Hardy constant \((Q-2)^2/4\)
replaces the coefficient \(\alpha(Q-2-\alpha)\) of the linear term
in \eqref{eq:profile}. Thus \(\lambda_\Phi\) differs from the first
eigenvalue of the linearized angular equation
(see the discussion in Section~\ref{sec:first}).

Testing \eqref{eq:lambda} with \(\Phi\) itself and using
\eqref{eq:profile}, we obtain
\begin{equation}\label{eq:trial}
 4\lambda_\Phi\le\frac{(Q-2)^2}{4}-p\alpha(Q-2-\alpha)
 -4(p-1)\frac{\displaystyle\int_0^\pi s^n\Phi_\theta^2\dd\theta}
              {\displaystyle\int_0^\pi s^n\Phi^2\dd\theta}.
\end{equation}
The first two terms on the right-hand side of \eqref{eq:trial} recover
the classical Euclidean stability criterion for the singular radial
solution in \(\RR^Q\). The last term represents the additional angular
energy cost imposed by the anisotropic geometry of the Heisenberg group.

The first difference in the existence of nontrivial stable entire
solutions occurs at \(p=\JL(Q)\). At precisely this exponent, the sharp
radial Hardy constant arising from stability exactly balances the
contribution of scaling in \eqref{eq:trial}. Since \eqref{eq:profile} admits no nonzero constant
solution, the angular energy cost alone forces \(\lambda_\Phi<0\)
for every regular profile.
This observation was the starting point of the present work.

In view of Proposition~\ref{prop:profiles}, it suffices to show that the maximum of \(\lambda_\Phi\) over all regular profiles, including those that change sign, is attained by a positive profile and to determine the sign of this maximum.
Even among positive regular profiles, Wei and Wu~\cite[Theorem~1.2]{WW}
established the existence of infinitely many solutions for each \(p\)
in the range \eqref{eq:two-exponents}.
However, any two distinct positive profiles must cross, so the
potentials in \eqref{eq:lambda} cannot be ordered pointwise.
This makes a direct comparison of the first stability eigenvalues
difficult.

Surprisingly, we find that all regular profiles at a fixed
exponent \(p\) share the explicit eigenvalue
\[
 \frac{(n-2-\alpha)^2}{4}.
\]
Indeed, by invariance under central translations,
\(\partial_t S_\Phi\) solves the linearized equation, and its
angular part is a corresponding eigenfunction.
We note that Xu and Yang~\cite[Lemma~2.2.1]{XY} made the same observation in a different range of exponents.

We next seek to determine the position of this common eigenvalue
in the spectrum. Since the corresponding eigenfunction necessarily
changes sign, the common eigenvalue cannot be the first. Thus,
\[
 \lambda_2(\Phi)\le\frac{(n-2-\alpha)^2}{4}.
\]
The key observation is that equality holds if and only if
\(\Psi(\theta)\), the restriction of \(S_\Phi\) to the unit cylinder
\(|z|=1\), has exactly one interior critical point
(see Lemma~\ref{lem:central}).

It is natural to conjecture that a profile maximizing the second
stability eigenvalue may also maximize the first.
The reflection symmetry of \eqref{eq:profile} about the equator
suggests looking for a symmetric profile attaining this bound.
We call a positive regular profile \(\Phi\) a \emph{reference profile} if
\begin{equation}\label{eq:reference}
 \Phi(\pi-\theta)=\Phi(\theta),\qquad
 \Psi_\theta<0\quad\text{for }\frac{\pi}{2}<\theta<\pi.
\end{equation}
For each fixed \(z\ne0\), this means that \(S_\Phi(z,t)\) is even
in \(t\) and strictly decreasing for \(t>0\). We construct such
a profile by shooting from the equator.

Our second main result gives a spectral characterization of the
critical exponent in Theorem~\ref{thm:interval}. We show that the reference profile also maximizes the first stability eigenvalue among all regular profiles at the same exponent.
For the spectral analysis we include the upper endpoint \(\JL(Q-2)\)
when it is finite.

\begin{theorem}[Spectral characterization of the critical exponent]\label{thm:profile}
Let \(n\ge5\). The following assertions hold.
\begin{list}{}{\setlength{\leftmargin}{2em}}
\item[\textup{(i)}] \textup{Existence and uniqueness.}
For \(\JL(Q)\le p\le\JL(Q-2)\), there exists a unique reference profile
\(\Phi_p\), depending smoothly on \(p\).
\item[\textup{(ii)}] \textup{Spectral comparison.}
For every regular profile \(\widetilde\Phi\) at the same exponent,
\begin{equation}\label{eq:comparison-intro}
 \lambda_{\widetilde\Phi}\le\lambda_{\Phi_p},
 \qquad\text{with equality if and only if }\widetilde\Phi=\pm\Phi_p.
\end{equation}
\item[\textup{(iii)}] \textup{Monotonicity.}
The function
\[
 \lambda(p):=\lambda_{\Phi_p}
\]
is continuous for \(\JL(Q)\le p\le\JL(Q-2)\) and satisfies
\(\lambda'(p)>0\) for \(\JL(Q)<p<\JL(Q-2)\).
Its unique zero in \((\JL(Q),\JL(Q-2))\) is \(p^*(n)\).
\end{list}
\end{theorem}

Combining Proposition~\ref{prop:profiles} with
Theorem~\ref{thm:profile}, we conclude that for \(\JL(Q)\le p<{\JL(Q-2)}\),
equation~\eqref{eq:problem} admits a nontrivial stable cylindrical
entire solution if and only if
\[
 \lambda(p)=\max_\Phi\lambda_\Phi\ge0,
\]
where the maximum is taken over all regular profiles at \(p\).
For necessity, the angular profile \(\widetilde\Phi\) of any blow-down is stable. Hence \eqref{eq:comparison-intro} gives \(\lambda_{\Phi_p}\ge\lambda_{\widetilde\Phi}\ge0\).
For sufficiency, the positivity of \(\Phi_p\) allows us to apply
the recovery argument.

At \(p=p^*(n)\), stability forces equality in
\eqref{eq:comparison-intro}, singling out \(\Phi_p\) among the
infinitely many positive regular profiles. This rigidity also
leads to the uniqueness of the blow-down.

\Needspace{8\baselineskip}
\begin{corollary}[Uniqueness of the blow-down at the critical exponent]\label{cor:endpoint}
Let \(n\ge5\) and \(p=p^*(n)\). The only stable regular profiles are
\(\pm\Phi_p\). For every nontrivial stable cylindrical entire solution
\(u\) of \eqref{eq:problem}, there exists a unique \(\sigma\in\{-1,1\}\)
such that
\begin{equation}\label{eq:limit}
 u_L\longrightarrow \sigma S_{\Phi_p}
 \quad\text{strongly in } L^{p+1}_{\loc}(\HH^n)\cap HW^{1,2}_{\loc}(\HH^n)
 \quad\text{as } L\to\infty .
\end{equation}
If \(u>0\), then \(\sigma=1\).
\end{corollary}

\Needspace{10\baselineskip}
The angular energy estimate \eqref{eq:trial} suggests considering the angular variation of one profile relative to another. More precisely, taking \(\Phi_p\) as a reference,
we show that the spectral gap
\[
 \lambda_{\Phi_p}-\lambda_{\widetilde\Phi}
\]
controls a weighted angular energy of the ratio
\(\widetilde\Phi/\Phi_p\). This allows us to compare the first
stability eigenvalues even when the profiles cross. Equality forces
the ratio to be constant, which also yields the uniqueness of the
reference profile.

Central translations play a further role in the proof of monotonicity.
The explicit second eigenvalue has positive derivative with respect to \(p\). In the formulas for the first two eigenvalue derivatives, the variation of the potential is weighted by the squares of the respective eigenfunctions. The crucial observation is that
the first eigenfunction gives relatively more weight than the
second to the region near the equator, where the relative rate
of decrease of the potential is greatest. This allows us to transfer the
positivity of the derivative from the second eigenvalue to the first.
Together with the endpoint estimates, this establishes the existence
and uniqueness of~\(p^*(n)\).

Both arguments rely on a maximum principle for the derivative of a relative variation. To prove it, we use the eigenfunction generated by central translations.

The paper is organized as follows. Section~\ref{sec:prelim} collects some preliminary results. We prove Proposition~\ref{prop:profiles} in Section~\ref{sec:recovery} and construct a reference profile in Section~\ref{sec:spectrum}. Section~\ref{sec:flux} establishes the maximum principle and the even nondegeneracy of reference profiles. In Section~\ref{sec:compare} we prove Theorem~\ref{thm:profile}\textup{(i)--(ii)}. In Section~\ref{sec:mono} we prove Theorem~\ref{thm:profile}\textup{(iii)} and complete the proofs of Theorem~\ref{thm:interval} and Corollary~\ref{cor:endpoint}.

\section{Preliminaries on the Heisenberg group}\label{sec:prelim}

\subsection{Horizontal derivatives and dilations}

Identify \(z=x+iy\) with \((x,y)\in\RR^{2n}\) and set \(Jz=(-y,x)\).
The group law
\[
 (z,t)\circ(w,\sigma)
 =\bigl(z+w,t+\sigma+\tfrac12\langle Jz,w\rangle\bigr)
\]
gives the left-invariant horizontal vector fields
\[
 X_j=\partial_{x_j}-\tfrac12 y_j\partial_t,\qquad
 Y_j=\partial_{y_j}+\tfrac12 x_j\partial_t,\qquad 1\le j\le n.
\]
They have zero divergence with respect to Lebesgue measure \(\dd\xi\), and
\[
 \begin{aligned}
 \grad u&=(X_1u,\ldots,X_nu,Y_1u,\ldots,Y_nu)
          =\nabla_z u+\tfrac12(Jz)u_t,\\
 \lap u&=\sum_{j=1}^n(X_j^2+Y_j^2)u
 =\Delta_z u+\tfrac14|z|^2u_{tt}+\langle Jz,\nabla_z u_t\rangle .
 \end{aligned}
\]
We write \(B_R=\{\rho<R\}\) and denote by \(HW^{1,2}(\Omega)\) the space
of \(L^2(\Omega)\) functions with distributional horizontal derivatives
in \(L^2(\Omega)\), and by \(HW^{1,2}_0(\Omega)\) the closure of
\(C_c^\infty(\Omega)\) in this space.

Under the dilations \(\delta_L\) we have
\[
 \det D\delta_L=L^Q,\qquad
 \grad(u\circ\delta_L)=L(\grad u)\circ\delta_L .
\]
Since \(\alpha(p-1)=2\), the rescaling \(u_L=L^\alpha u\circ\delta_L\) preserves
\eqref{eq:problem} and multiplies both sides of \eqref{eq:stability}
by \(L^{2-Q}\) when the test function is replaced by
\(\varphi\circ\delta_L\) on \(\delta_{1/L}\Omega\).

\subsection{Cylindrical polar coordinates and invariant tests}\label{sec:polar}

For cylindrical functions, the natural dilations
\[
 (z,t)\mapsto(Lz,L^2t)
\]
act isotropically on the variables
\[
 a=|z|^2,\qquad \eta=4t,
\]
since \((a,\eta)\mapsto(L^2a,L^2\eta)\). Following Wei and
Wu~\cite[Section~2]{WW}, we introduce polar coordinates in the
half-plane \(a>0\) by
\[
 a=\rho^2\sin\theta,\qquad \eta=\rho^2\cos\theta,\qquad 0<\theta<\pi,
\]
so that
\[
 \rho=(|z|^4+16t^2)^{1/4},\qquad
 \theta=\operatorname{arccot}\frac{4t}{|z|^2}.
\]
In these coordinates, the dilations act only on \(\rho\), leaving
\(\theta\) unchanged.

Writing \(s=\sin\theta\) and \(\sigma=z/|z|\in\mathbb S^{2n-1}\), we have
\[
 (z,t)=\left(\rho\sqrt{s}\,\sigma,\frac{\rho^2}{4}\cos\theta\right).
\]
On the unit gauge sphere \(\Sigma=\partial B_1\), the angles
\(\theta=0,\pi\) correspond to the two poles on the central axis,
and \(\theta=\pi/2\) to the equator \(t=0\).

Let \(\dd\mu=\dd S/|\nabla\rho|\) on \(\Sigma\), with Euclidean surface
measure and gradient. Since
\[
 \dd\xi=\tfrac18 a^{n-1}\dd a\dd\eta\dd\sigma,\qquad
 \left|\frac{\partial(a,\eta)}{\partial(\rho,\theta)}\right|=2\rho^3,
\]
the coarea formula gives, for \(\xi=\delta_\rho\nu\), \(\nu\in\Sigma\),
\begin{equation}\label{eq:polar-volume}
 \dd\xi=\rho^{Q-1}\dd\rho\dd\mu(\nu),\qquad
 \dd\mu(\nu)=\tfrac14s^{n-1}\dd\theta\dd\sigma.
\end{equation}

For cylindrical functions \(f,h\), we have
\[
 \grad f=2zf_a+2Jz f_\eta.
\]
Since \(z\perp Jz\) and the polar radius in the \((a,\eta)\)-plane
is \(\rho^2\), we obtain
\begin{equation}\label{eq:polar-gradient}
 \begin{aligned}
 \langle\grad f,\grad h\rangle
 &=4a(f_a h_a+f_\eta h_\eta)\\
 &=4a\left(\frac{f_\rho h_\rho}{4\rho^2}
           +\frac{f_\theta h_\theta}{\rho^4}\right)\\
 &=s\big(f_\rho h_\rho+4\rho^{-2}f_\theta h_\theta\big).
 \end{aligned}
\end{equation}
The extra factor \(s\) changes the angular weight from \(s^{n-1}\)
in the volume integral to \(s^n\) in the Dirichlet energy.

For a cylindrical function \(u\in C^2\), \(\lap u\) is again cylindrical.
Testing against cylindrical functions supported away from the central
axis and integrating by parts in
\eqref{eq:polar-volume}--\eqref{eq:polar-gradient}, we obtain, for \(z\ne0\),
\[
 \lap u=\frac{s}{\rho^{Q-1}}\big(\rho^{Q-1}u_\rho\big)_\rho
 +\frac{4s^{1-n}}{\rho^2}\big(s^nu_\theta\big)_\theta.
\]
In particular, for \(f\in C^2(0,\pi)\) and \(\gamma\in\RR\),
\begin{equation}\label{eq:polar-laplacian}
 -\lap\big(\rho^{-\gamma}f(\theta)\big)
 =\rho^{-\gamma-2}s^{1-n}
 \left[-4(s^nf_\theta)_\theta+\gamma(Q-2-\gamma)s^nf\right].
\end{equation}
Taking \(\gamma=\alpha\) and \(f=\Phi\) in \eqref{eq:polar-laplacian}
yields the angular equation~\eqref{eq:profile}.

The next lemma allows us to use \eqref{eq:polar-gradient} to test
stability under arbitrary perturbations.
For a cylindrical potential, averaging the square of a test function over \(U(n)\) leaves the potential term unchanged.

\begin{lemma}[Invariant tests]\label{lem:invariant}
Assume \(n\ge2\). Let \(\Omega=\HH^n\) or \(\HH^n\setminus\{0\}\), and let
\(V\in L^1_{\loc}(\Omega)\) be nonnegative and cylindrical. Then
\[
 \int_\Omega V\varphi^2\dd\xi\le\int_\Omega|\grad\varphi|^2\dd\xi
 \qquad\text{for all }\varphi\in C_c^\infty(\Omega)
\]
if and only if the inequality holds for all cylindrical tests in
\(C_c^\infty(\Omega)\) supported away from the central axis.
\end{lemma}

\begin{proof}
Suppose the inequality holds for the restricted class of tests.
Let \(\varphi\in C_c^\infty(\Omega)\) be cylindrical and take a smooth
radial cutoff \(\chi_\delta(z)\) satisfying
\[
 \chi_\delta=
 \begin{cases}
  0,&|z|\le\delta,\\
  1,&|z|\ge2\delta,
 \end{cases}
 \qquad |\nabla_z\chi_\delta|\le C/\delta.
\]
Since
\[
 \int_\Omega\varphi^2|\grad\chi_\delta|^2\dd\xi
 \le C_\varphi\delta^{2n-2}\to0,
\]
testing with \(\chi_\delta\varphi\) and letting \(\delta\to0\) gives
the inequality for \(\varphi\).

For arbitrary \(\varphi\in C_c^\infty(\Omega)\), set
\[
 \varphi_g(z,t)=\varphi(gz,t),\qquad
 \varphi_\varepsilon=
 \left(\varepsilon^2+\int_{U(n)}\varphi_g^2\dd g\right)^{1/2}
 -\varepsilon,
\]
where \(\dd g\) is the normalized Haar measure on \(U(n)\).
Then \(\varphi_\varepsilon\in C_c^\infty(\Omega)\) is cylindrical.
By Cauchy--Schwarz,
\[
 |\grad\varphi_\varepsilon|^2
 =\frac{\displaystyle\left|\int_{U(n)}
 \varphi_g\grad\varphi_g\dd g\right|^2}
 {\displaystyle\varepsilon^2+\int_{U(n)}\varphi_g^2\dd g}
 \le\int_{U(n)}|\grad\varphi_g|^2\dd g.
\]
Testing with \(\varphi_\varepsilon\) and using the invariance of the
horizontal metric, we obtain
\[
 \int_\Omega V\varphi_\varepsilon^2\dd\xi
 \le\int_\Omega|\grad\varphi_\varepsilon|^2\dd\xi
 \le\int_\Omega|\grad\varphi|^2\dd\xi.
\]
Since \(V\) is cylindrical, monotone convergence gives
\[
 \lim_{\varepsilon\downarrow0}\int_\Omega V\varphi_\varepsilon^2\dd\xi
 =\int_\Omega V\varphi^2\dd\xi. \qedhere
\]
\end{proof}

\Needspace{10\baselineskip}
\subsection{The angular energy space}\label{sec:angular-energy}

Fix \(0\ne\chi\in C_c^\infty(0,\infty)\). For
\(f(\rho,\theta)=\chi(\rho)\psi(\theta)\) with
\(\psi\in C_c^\infty(0,\pi)\), \eqref{eq:polar-volume}--\eqref{eq:polar-gradient} give
\[
 \begin{aligned}
 \frac{1}{|\mathbb S^{2n-1}|}\int_{\HH^n}|\grad f|^2\dd\xi
 &=\frac14\left(\int_0^\infty\rho^{Q-1}\chi_\rho^2\dd\rho\right)
   \int_0^\pi s^n\psi^2\dd\theta\\
 &\quad+\left(\int_0^\infty\rho^{Q-3}\chi^2\dd\rho\right)
   \int_0^\pi s^n\psi_\theta^2\dd\theta.
 \end{aligned}
\]
We therefore define \(\mathcal D\) as the completion of
\(C_c^\infty(0,\pi)\) with respect to the norm
\[
 \|\psi\|_{\mathcal D}^2
 :=\int_0^\pi s^n\left(\psi_\theta^2+\psi^2\right)\dd\theta.
\]

\begin{lemma}\label{lem:angular-space}
Assume \(n\ge2\). For every \(\psi\in\mathcal D\), we have
\begin{equation}\label{eq:angular-norm}
 \|\psi\|_{\mathcal D}^2
 \asymp\int_0^\pi\left(s^n\psi_\theta^2+s^{n-2}\psi^2\right)\dd\theta
 \asymp\int_0^\pi\left|(s^{n/2}\psi)_\theta\right|^2\dd\theta.
\end{equation}
Multiplication by \(s^{n/2}\) defines an isomorphism from \(\mathcal D\)
onto \(H^1_0(0,\pi)\). In particular, \(C^1([0,\pi])\subset\mathcal D\),
and \(\mathcal D\) embeds compactly into \(L^2((0,\pi),s^n\dd\theta)\).
\end{lemma}

\begin{proof}
For \(\psi\in C_c^\infty(0,\pi)\), set \(v=s^{n/2}\psi\). Then
\[
 s^{n/2}\psi_\theta=v_\theta-\frac n2v\cot\theta.
\]
Since \((\cot\theta)_\theta=-s^{-2}\), integration by parts and
Cauchy--Schwarz give
\[
 \int_0^\pi\frac{v^2}{s^2}\dd\theta
 =2\int_0^\pi v v_\theta\cot\theta\dd\theta
 \le 4\int_0^\pi v_\theta^2\dd\theta.
\]
Expanding the square, we obtain
\[
 \begin{aligned}
 \int_0^\pi s^n\left(\psi_\theta^2+\frac{n^2}{4}\psi^2\right)\dd\theta
 &=\int_0^\pi\left[\left(v_\theta-\frac n2v\cot\theta\right)^2
                  +\frac{n^2}{4}v^2\right]\dd\theta\\
 &=\int_0^\pi\left(v_\theta^2+\frac{n(n-2)}{4s^2}v^2\right)\dd\theta.
 \end{aligned}
\]
Since \(n\ge2\), \eqref{eq:angular-norm} follows. Multiplication by
\(s^{n/2}\) maps \(C_c^\infty(0,\pi)\) onto itself, and hence extends
to an isomorphism from \(\mathcal D\) onto \(H^1_0(0,\pi)\).

If \(\psi\in C^1([0,\pi])\), then \(s^{n/2}\psi\) is \(C^1\) and
vanishes at both endpoints, so \(\psi\in\mathcal D\).
Finally, the compact embedding follows from that of \(H^1_0(0,\pi)\)
into \(L^2(0,\pi)\) and the identity
\[
 \int_0^\pi s^n\psi^2\dd\theta=\int_0^\pi v^2\dd\theta. \qedhere
\]
\end{proof}

\section{Stable entire solutions and regular profiles}\label{sec:recovery}

In this section we show that, in the range \eqref{eq:two-exponents},
equation~\eqref{eq:problem} admits a positive stable cylindrical entire
solution if and only if it admits a positive stable homogeneous solution.
More precisely, we prove Proposition~\ref{prop:profiles}.

The power estimate in \S\ref{sec:power} yields nonexistence of nontrivial stable entire solutions for \(1<p<\JL(Q)\) without any symmetry assumption. For \(p\ge \JL(Q)\), it gives the uniform local bounds needed for blow-down. In \S\ref{sec:blowdown} the upper bound \(p<\JL(Q-2)\) enters only when we use the same estimate to establish regularity at the poles.

In \S\ref{sec:construct} we prove the recovery assertion of
Proposition~\ref{prop:profiles}\textup{(ii)} for all \(p\ge\JL(Q)\)
and then establish the realization assertion of
Proposition~\ref{prop:profiles}\textup{(iii)} in the range
\eqref{eq:two-exponents}.

\subsection{A power estimate and nonexistence}\label{sec:power}

We adapt the argument of Farina~\cite[Proposition~4]{Farina} to prove
the following power estimate. For the Baouendi--Grushin analogue,
see Chen and Liao~\cite[Lemma~3.1 and Remark~3.2]{CL}.

\begin{lemma}\label{lem:power}
Let \(n\ge1\) and let \(u\) be a stable entire solution of \eqref{eq:problem}.
Set
\[
 \kappa_p=2p-1+2\sqrt{p(p-1)}.
\]
For every \(1<\kappa<\kappa_p\), there exists \(C=C(n,p,\kappa)>0\) such that
\begin{equation}\label{eq:power}
 \int_{B_R}|u|^{\kappa+p}\dd\xi\le C R^{Q-\alpha(\kappa+p)}\qquad (R>0).
\end{equation}
\end{lemma}

\begin{proof}
Testing \eqref{eq:problem} with \(|u|^{\kappa-1}u\chi^2\), where
\(\chi\in C_c^\infty(\HH^n)\), we obtain
\[
 \begin{aligned}
 \int |u|^{\kappa+p}\chi^2
 &=\int \grad u\cdot\grad\bigl(|u|^{\kappa-1}u\chi^2\bigr)\\
 &=\kappa\int |u|^{\kappa-1}|\grad u|^2\chi^2
 +\frac1{\kappa+1}\int \grad\bigl(|u|^{\kappa+1}\bigr)\cdot\grad(\chi^2)\\
 &=\kappa\int |u|^{\kappa-1}|\grad u|^2\chi^2
 -\frac1{\kappa+1}\int |u|^{\kappa+1}\lap(\chi^2).
 \end{aligned}
\]
Likewise, taking \(\varphi=|u|^{(\kappa-1)/2}u\chi\) in
\eqref{eq:stability} gives
\[
 \begin{aligned}
 p\int |u|^{\kappa+p}\chi^2
 &\le \frac{(\kappa+1)^2}{4}\int |u|^{\kappa-1}|\grad u|^2\chi^2\\
 &\quad+\int |u|^{\kappa+1}\left(|\grad\chi|^2-\tfrac12\lap(\chi^2)\right).
 \end{aligned}
\]
Eliminating the integral containing \(|\grad u|^2\), we find
\[
 \begin{aligned}
 &\left(p-\frac{(\kappa+1)^2}{4\kappa}\right)\int |u|^{\kappa+p}\chi^2\\
 &\qquad\le\int |u|^{\kappa+1}\left(
 |\grad\chi|^2-\frac{\kappa-1}{4\kappa}\lap(\chi^2)\right).
 \end{aligned}
\]
For \(1<\kappa<\kappa_p\), the coefficient on the left-hand side is positive.

Take \(\chi=\psi^j\), where \(\psi\in C_c^\infty(\HH^n)\),
\(0\le\psi\le1\), and \(j\) is the least integer satisfying
\[
 j\ge\frac{\kappa+p}{p-1}.
\]
Then
\[
 \int |u|^{\kappa+p}\psi^{2j}
 \le C\int |u|^{\kappa+1}\psi^{2j-2}
 \left(|\grad\psi|^2+\psi|\lap\psi|\right).
\]
Since
\[
 (2j-2)\frac{\kappa+p}{\kappa+1}\ge 2j,
\]
H\"older's inequality yields
\[
 \int |u|^{\kappa+p}\psi^{2j}
 \le C\int\left(|\grad\psi|^2+\psi|\lap\psi|\right)^{\frac{\kappa+p}{p-1}}.
\]

Now take \(\psi(\xi)=\eta(\rho(\xi)/R)\), where
\(\eta\in C_c^\infty((-2,2))\), \(0\le\eta\le1\), and \(\eta=1\)
on \([-1,1]\). Since
\[
 |\grad\psi|\le CR^{-1},\qquad |\lap\psi|\le CR^{-2},
\]
we obtain
\[
 \int_{B_R}|u|^{\kappa+p}\dd\xi
 \le CR^{Q-\frac{2(\kappa+p)}{p-1}},
\]
which proves \eqref{eq:power}.
\end{proof}

Lemma~\ref{lem:power} yields the following nonexistence result
without any symmetry assumption.

\begin{corollary}[Nonexistence]\label{cor:nonexistence}
Let \(n\ge1\) and \(1<p<\JL(Q)\). Then every stable entire solution
of \eqref{eq:problem} is identically zero.
\end{corollary}

\begin{proof}
The function
\[
 \alpha(\kappa_p+p)=6+\frac{4}{p-1}+4\sqrt{\frac{p}{p-1}}
\]
decreases strictly from \(+\infty\) to \(10\) as \(p\) increases from
\(1\) to \(+\infty\), and equals \(Q\) at \(p=\JL(Q)\) when \(Q>10\).
Thus, for \(1<p<\JL(Q)\), we can choose \(1<\kappa<\kappa_p\) such that
\[
 Q-\alpha(\kappa+p)<0.
\]
Letting \(R\to\infty\) in \eqref{eq:power}, we obtain \(u\equiv0\).
\end{proof}

\subsection{Blow-down and regularity at the poles}\label{sec:blowdown}

Recall that
\[
 u_L=L^\alpha u\circ\delta_L,\qquad
 S_\Phi=\rho^{-\alpha}\Phi(\theta),\qquad
 \alpha=\frac{2}{p-1}.
\]
In view of Corollary~\ref{cor:nonexistence}, we henceforth assume
that \(n\ge5\) and \(p\ge\JL(Q)\), unless otherwise stated.
In particular,
\begin{equation}\label{eq:range}
 0<\alpha\le n-1-\sqrt{2n+1}<n-2.
\end{equation}

For cylindrical solutions, we adapt the monotonicity argument of
Chen and Liao~\cite{CL}.
The positivity of the limiting energy ensures that the blow-down limit is nontrivial. The vanishing of the energy increments yields homogeneity.

\begin{lemma}[Homogeneous blow-down]\label{lem:infty}
Let \(p\ge \JL(Q)\) and let \(u\) be a nontrivial stable cylindrical
entire solution of \eqref{eq:problem}. For every sequence
\(L_j\to\infty\), there is a subsequence along which
\[
 u_{L_j}\longrightarrow V
 \quad\text{strongly in }L^{p+1}_{\loc}(\HH^n)\cap HW^{1,2}_{\loc}(\HH^n).
\]
The limit \(V\) is a nonzero stable cylindrical weak solution of
\[
 -\lap V=|V|^{p-1}V\qquad\text{in }\HH^n,
\]
homogeneous of degree \(-\alpha\). Moreover,
\(V\in L^{\kappa+p}_{\loc}(\HH^n)\) for every \(1<\kappa<\kappa_p\).
\end{lemma}

\begin{proof}
\textbf{Step 1. Monotonicity.}
With \(\Sigma\) and \(\dd\mu\) as in \eqref{eq:polar-volume}, set
\[
 Z=z\cdot\nabla_z+2t\partial_t,\qquad
 \dot u_L=L\partial_L u_L=Zu_L+\alpha u_L .
\]
For cylindrical \(f\in C^1\), \eqref{eq:polar-gradient} and
\(Zf=\rho f_\rho\) give
\[
 \langle\grad f,\grad\rho\rangle=|z|^2 Zf\qquad\text{on }\Sigma.
\]

Define
\begin{equation}\label{eq:weiss}
 W(L)=\int_{B_1}\left(\frac{|\grad u_L|^2}{2}
          -\frac{|u_L|^{p+1}}{p+1}\right)\dd\xi
          +\frac{\alpha}{2}\int_\Sigma |z|^2u_L^2\dd\mu .
\end{equation}
Differentiating and integrating by parts using \eqref{eq:problem}, we obtain
\begin{equation}\label{eq:energy}
 \begin{aligned}
 LW'(L)
 &=\int_\Sigma\dot u_L
   \big(\langle\grad u_L,\grad\rho\rangle+\alpha|z|^2u_L\big)\dd\mu\\
 &=\int_\Sigma |z|^2|\dot u_L|^2\dd\mu\ge0 .
 \end{aligned}
\end{equation}

\noindent\textbf{Step 2. Energy bounds.}
Since \(u\) is \(C^1\) near the origin, \(u_L\) and \(\grad u_L\)
converge uniformly to zero on \(B_1\) as \(L\downarrow0\).
Hence \(W(0+)=0\).

Fix \(R>0\) and take \(\chi\in C_c^\infty(B_{2R})\) with
\(\chi=1\) on \(B_R\). Testing \eqref{eq:problem} for \(u_L\)
with \(\chi^2u_L\), we obtain
\[
 \int|\grad(\chi u_L)|^2\dd\xi
 =\int\big(\chi^2|u_L|^{p+1}+u_L^2|\grad\chi|^2\big)\dd\xi .
\]
Since \(u_L\) is stable, \eqref{eq:power} holds uniformly in \(L>0\).
For \(1<\kappa<\kappa_p\), we have \(\kappa+p>p+1>2\).
Thus H\"older's inequality yields
\begin{equation}\label{eq:local-energy}
 \sup_{L>0}\int_{B_R}(|\grad u_L|^2+|u_L|^{p+1})\dd\xi<\infty
 \qquad(R>0).
\end{equation}

For \(1\le r\le2\), by monotonicity and the identity
\(u_{rL}=r^\alpha u_L\circ\delta_r\), we have
\[
 \begin{aligned}
 W(L)\le W(rL)
 \le\frac{r^{2\alpha+2-Q}}{2}\int_{B_r}|\grad u_L|^2\dd\xi
 +\frac{\alpha r^{2\alpha}}{2}
 \int_\Sigma |z|^2(u_L\circ\delta_r)^2\dd\mu .
 \end{aligned}
\]
Since \(2\alpha+2<Q\) and \(|z|\le1\) on \(\Sigma\), integrating
over \(1<r<2\) and using \eqref{eq:polar-volume}, we obtain
\begin{equation}\label{eq:trace}
 W(L)\le\frac12\int_{B_2}|\grad u_L|^2\dd\xi
 +\frac{\alpha}{2}\int_{B_2\setminus B_1}u_L^2\dd\xi .
\end{equation}
It follows from \eqref{eq:local-energy} that \(W\) is bounded above.

If \(W\equiv0\), then \eqref{eq:energy} and continuity give
\(\dot u_L=0\) on \(\Sigma\) for every \(L>0\).
Hence \(u_L|_\Sigma\) is independent of \(L\) and vanishes by letting
\(L\downarrow0\). This would imply \(u\equiv0\), a contradiction.
Therefore,
\[
 0<W_\infty:=\lim_{L\to\infty}W(L)<\infty .
\]

\Needspace{5\baselineskip}
\noindent\textbf{Step 3. Compactness and nonvanishing.}
Set \(u_j=u_{L_j}\). By \eqref{eq:local-energy}, \((u_j)\) is bounded in
\(HW^{1,2}_{\loc}(\HH^n)\). Hence, up to a subsequence,
\[
 u_j\rightharpoonup V\qquad\text{in }HW^{1,2}_{\loc}(\HH^n).
\]
Moreover, by the local compact embedding into \(L^2\), we may assume that
\[
 u_j\to V\qquad\text{strongly in }L^2_{\loc}(\HH^n)
 \quad\text{and a.e. in }\HH^n.
\]
By \eqref{eq:power} and Fatou's lemma,
\[
 V\in L^{\kappa+p}_{\loc}(\HH^n)\qquad(1<\kappa<\kappa_p).
\]
Since \(2<p+1<\kappa+p\), interpolation and \eqref{eq:power} yield
\[
 u_j\longrightarrow V\qquad\text{strongly in }L^{p+1}_{\loc}(\HH^n).
\]

Let \(D=u_j-u_i\). Testing the difference of the equations for
\(u_j\) and \(u_i\) with \(\chi^2D\), where
\(\chi\in C_c^\infty(\HH^n)\), we obtain
\[
 \begin{aligned}
 \int|\grad(\chi D)|^2\dd\xi
 &=\int\chi^2\big(|u_j|^{p-1}u_j-|u_i|^{p-1}u_i\big)D\dd\xi\\
 &\quad+\int D^2|\grad\chi|^2\dd\xi .
 \end{aligned}
\]
By H\"older's inequality, the right-hand side tends to zero as
\(i,j\to\infty\). Hence
\[
 u_j\longrightarrow V\qquad\text{strongly in }HW^{1,2}_{\loc}(\HH^n).
\]

Passing to the limit in \eqref{eq:problem} and applying Fatou's
lemma in \eqref{eq:stability}, we obtain, for every
\(\varphi\in C_c^\infty(\HH^n)\),
\[
 \begin{aligned}
 \int\langle\grad V,\grad\varphi\rangle\dd\xi
 &=\int |V|^{p-1}V\varphi\dd\xi,\\
 p\int |V|^{p-1}\varphi^2\dd\xi
 &\le\int|\grad\varphi|^2\dd\xi .
 \end{aligned}
\]
The limit \(V\) is cylindrical. If \(V=0\), the strong convergence
in \(HW^{1,2}(B_2)\) and \eqref{eq:trace} imply that
\(W(L_j)\to0\), contradicting \(W_\infty>0\).

\noindent\textbf{Step 4. Homogeneity.}
Since
\[
 \dot u_{rL_j}=r^\alpha(Zu_j+\alpha u_j)\circ\delta_r,
\]
it follows from \eqref{eq:energy} and \eqref{eq:polar-volume} that,
for \(0<r_1<r_2\),
\begin{equation}\label{eq:hom-defect}
 \begin{aligned}
 &W(r_2L_j)-W(r_1L_j)\\
 &\quad=\int_{r_1}^{r_2}r^{2\alpha-1}
 \int_\Sigma |z|^2\big|(Zu_j+\alpha u_j)\circ\delta_r\big|^2\dd\mu\dd r\\
 &\quad=\int_{\{r_1<\rho<r_2\}}\rho^{2\alpha-Q-2}|z|^2
 |Zu_j+\alpha u_j|^2\dd\xi\longrightarrow0 .
 \end{aligned}
\end{equation}

Hence \(Zu_j+\alpha u_j\to0\) in \(L^2_{\loc}\) away from the
central axis. Passing to the limit, we obtain
\[
 ZV+\alpha V=0
\]
in the sense of distributions away from the axis.
Since \(Z=\rho\partial_\rho\), we have
\[
 \partial_\rho(\rho^\alpha V)=0.
\]
Thus \(V\) is homogeneous of degree \(-\alpha\).
\end{proof}

As we shall see in the proof of Proposition~\ref{prop:profiles}\textup{(i)},
the angular profile of the blow-down limit in Lemma~\ref{lem:infty}
is a weak solution of \eqref{eq:profile}. We now study the regularity
of such solutions, particularly at the two poles of \(\Sigma\),
where \eqref{eq:profile} degenerates.

The integral condition in part~\textup{(ii)} below is motivated by the
local energy and higher integrability estimates in Lemma~\ref{lem:infty}.
Under this condition, we first derive a growth estimate at each pole and then improve it by iteration to obtain boundedness.

\begin{lemma}[Regularity of angular profiles]\label{lem:poles}
Let \(p>1\) and let \(0\not\equiv\Phi\in H^1_{\loc}(0,\pi)\) be a weak
solution of \eqref{eq:profile}. Then \(\Phi\in C^2(0,\pi)\), and the
following assertions hold.
\begin{enumerate}
 \item[\textup{(i)}] \(\Phi\) is bounded if and only if it extends to a
 regular profile, i.e., to a function in \(C^1([0,\pi])\). In this case,
 the extension is obtained by setting
\[
 \Phi(0):=\lim_{\theta\downarrow0}\Phi(\theta),\qquad
 \Phi(\pi):=\lim_{\theta\uparrow\pi}\Phi(\theta).
\]
 Moreover, \(\Phi\) is smooth and nonzero near both poles, with
\begin{equation}\label{eq:pole-der}
 \Phi_\theta(0)=-\frac{|\Phi(0)|^{p-1}\Phi(0)}{4n},\qquad
 \Phi_\theta(\pi)=\frac{|\Phi(\pi)|^{p-1}\Phi(\pi)}{4n}.
\end{equation}
 \item[\textup{(ii)}] Suppose that \(p\ge \JL(Q)\) and that for some
 \(\kappa>1\) with \((\kappa+p)/(p-1)>n\),
\begin{equation}\label{eq:capbound}
 \int_0^\pi\big(s^{n-1}\,|\Phi|^{\kappa+p}
      +s^n\,\Phi_\theta^2\big)\dd\theta<\infty .
\end{equation}
 Then \(\Phi\) extends to a regular profile.
\end{enumerate}
\end{lemma}

\begin{proof}
Since \(\Phi\in H^1_{\loc}(0,\pi)\), the one-dimensional Sobolev embedding
yields \(\Phi\in C(0,\pi)\). By standard ODE regularity applied to \eqref{eq:profile},
\[
 s^n\Phi_\theta\in C^1(0,\pi),
 \qquad\text{hence}\qquad
 \Phi\in C^2(0,\pi).
\]

Since \eqref{eq:profile} is invariant under the reflection
\(\theta\mapsto\pi-\theta\), it suffices to consider the pole \(\theta=0\).
We first claim that if \(\Phi\) is bounded or satisfies \eqref{eq:capbound}, then
\[
 \ell:=\lim_{\theta\downarrow0}s^n\Phi_\theta(\theta)=0.
\]
Indeed, in either case, \eqref{eq:profile} implies that
\[
 (s^n\Phi_\theta)_\theta\in L^1(0,\pi),
\]
so that \(\ell\) exists and is finite. If \(\ell\ne0\), then
\[
 \Phi_\theta(\theta)\sim\ell\theta^{-n}\qquad\text{as }\theta\downarrow0.
\]
Thus, for sufficiently small \(\delta>0\),
\[
 |\Phi(\theta)-\Phi(\delta)|
 =\int_\theta^\delta|\Phi_\theta(v)|\dd v
 \asymp\int_\theta^\delta v^{-n}\dd v\longrightarrow\infty,
 \]
 \[
 \int_\theta^\delta\sin^n v\,\Phi_\theta^2(v)\dd v
 \asymp\int_\theta^\delta v^{-n}\dd v\longrightarrow\infty.
\]
The first contradicts boundedness and the second contradicts
\eqref{eq:capbound}. This proves the claim.

Integrating \eqref{eq:profile} from zero to \(\theta\), we obtain
\begin{equation}\label{eq:pole}
 \Phi_\theta(\theta)=\frac{1}{4s^n}\int_0^\theta
 \left[\alpha(Q-2-\alpha)\sin^n v\,\Phi(v)
 -\sin^{n-1}v\,|\Phi(v)|^{p-1}\Phi(v)\right]\dd v .
\end{equation}

\smallskip\noindent\textbf{Step 1. Bounded profiles.}
We show that every bounded profile extends smoothly to both poles,
is nonzero there and satisfies \eqref{eq:pole-der}.

Suppose that \(\Phi\) is bounded. By \eqref{eq:pole},
\[
 |\Phi_\theta(\theta)|
 \le \frac{C}{\sin^n\theta}\int_0^\theta\sin^{n-1}v\,\dd v
 =O(1)\qquad\text{as }\theta\downarrow0.
\]
Hence \(\Phi\) extends continuously to zero by setting
\[
 \Phi(0):=\lim_{\theta\downarrow0}\Phi(\theta)=:A.
\]
Applying l'H\^opital's rule to \eqref{eq:pole}, we obtain
\[
 \begin{aligned}
 \lim_{\theta\downarrow0}\Phi_\theta(\theta)
 &=\lim_{\theta\downarrow0}
 \frac{\alpha(Q-2-\alpha)s\Phi-|\Phi|^{p-1}\Phi}{4n\cos\theta}\\
 &=-\frac{|A|^{p-1}A}{4n}.
 \end{aligned}
\]
Thus \(\Phi\) is \(C^1\) up to \(\theta=0\).

\smallskip
We next show that \(A\ne0\) by establishing local uniqueness for a
prescribed pole value. For \(0<\delta\le1\) and \(f\in C[0,\delta]\),
define \(\cK_A f:=w\), where
\[
 \begin{cases}
 4(s^n w_\theta)_\theta
 =s^{n-1}\bigl[\alpha(Q-2-\alpha)sf-|f|^{p-1}f\bigr],\\[2mm]
 w(0)=A,\qquad \displaystyle\lim_{\theta\downarrow0}s^n w_\theta=0.
 \end{cases}
\]
By \eqref{eq:pole}, \(\Phi=\cK_A\Phi\).
On the closed ball of radius \(K>|A|\) in \(C[0,\delta]\), integration gives
\begin{equation}\label{eq:pole-contract}
 \begin{aligned}
 \|\cK_A f-\cK_A g\|_\infty
 &\le C_K\delta\|f-g\|_\infty,\\
 \|\cK_A f\|_\infty
 &\le |A|+C_K\delta K,
 \end{aligned}
\end{equation}
locally uniformly in \(p>1\).
For sufficiently small \(\delta\), this ball contains \(\Phi\)
and \(\cK_A\) is a contraction on it.

If \(A=0\), then both \(\Phi\) and the zero function are fixed points
of \(\cK_0\). Hence \(\Phi\equiv0\) on \([0,\delta]\) and, by standard
ODE uniqueness, on \((0,\pi)\), a contradiction.

\Needspace{13\baselineskip}
\smallskip
Finally, we prove that \(\Phi\) is smooth up to \(\theta=0\).
Since \(A\ne0\), the nonlinearity \(u\mapsto |u|^{p-1}u\) is smooth near \(A\).
With \(v=\theta t\) in \eqref{eq:pole}, the factor
\[
 \frac{\theta\sin^{n-1}(\theta t)}{\sin^n\theta}
 =t^{n-1}\left(\frac{\sin(\theta t)}{\theta t}\right)^{n-1}
 \left(\frac{\theta}{\sin\theta}\right)^n
\]
extends smoothly to \(\theta=0\). Differentiation under the integral sign
therefore yields, for sufficiently small \(\delta\),
\[
 \Phi\in C^k[0,\delta]\quad\Longrightarrow\quad
 \Phi_\theta\in C^k[0,\delta]\qquad(k\ge0).
\]
Thus \(\Phi\in C^\infty[0,\delta]\).
Reflection gives the same regularity at \(\pi\) and \eqref{eq:pole-der}.

\smallskip
Near any point \((0,t_0)\) with \(t_0\ne0\),
\[
 \min\{\theta,\pi-\theta\}=\arctan\frac{|z|^2}{4|t|}.
\]
Thus \(S_\Phi\) extends smoothly across the axis there and satisfies \eqref{eq:problem} by continuity.

\smallskip\noindent\textbf{Step 2. Boundedness from integrability.}
Under the assumptions of \textup{(ii)}, we show that \(\Phi\) is bounded
near both poles by successively improving its growth estimate.

We first derive an initial growth estimate near zero.
For \(0<\theta<\pi/4\), H\"older's inequality and \eqref{eq:capbound} give
\[
 \begin{aligned}
 \int_0^\theta\sin^{n-1}v\,|\Phi(v)|^p\dd v
 &\le C\theta^{n(1-p/(\kappa+p))},\\
 \int_0^\theta\sin^n v\,|\Phi(v)|\dd v
 &\le C\theta^{1+n(1-1/(\kappa+p))}.
 \end{aligned}
\]
Hence \eqref{eq:pole} yields
\[
 |\Phi_\theta(\theta)|\le C\theta^{-np/(\kappa+p)}.
\]
Since \((\kappa+p)/(p-1)>n\), we may choose
\[
 \max\left\{0,\frac{np}{\kappa+p}-1\right\}<d_0<\frac1{p-1}.
\]
Integrating from \(\theta\) to \(\pi/4\), we obtain
\[
 |\Phi(\theta)|\le C\theta^{-d_0}.
\]

\smallskip
We next improve this estimate. Suppose that
\[
 |\Phi(\theta)|\le C\theta^{-d}
 \qquad\text{for some }0<d\le d_0.
\]
By \eqref{eq:range},
\[
 pd<\frac p{p-1}=1+\frac\alpha2<n.
\]
Substituting into \eqref{eq:pole}, we obtain
\[
 \begin{aligned}
 |\Phi_\theta(\theta)|
 &\le C\theta^{-n}\big(\theta^{n+1-d}+\theta^{n-pd}\big)\\
 &\le C\theta^{-pd}.
 \end{aligned}
\]
Another integration gives
\[
 |\Phi(\theta)|\le C
 \begin{cases}
  1,&pd<1,\\
  1+|\log\theta|,&pd=1,\\
  \theta^{-(pd-1)},&pd>1.
 \end{cases}
\]

\smallskip
It remains to iterate this estimate. As long as \(pd>1\), we may
replace \(d\) by \(pd-1\). At each step, the exponent decreases by
\[
 d-(pd-1)=1-(p-1)d\ge 1-(p-1)d_0>0.
\]
Thus, after finitely many steps, \(pd\le1\). If \(pd=1\), then
\[
 |\Phi(\theta)|\le C(1+|\log\theta|)\le C\theta^{-1/(2p)},
\]
and one further iteration gives boundedness.

Hence \(\Phi\) is bounded near zero. Reflection gives boundedness
near \(\pi\), and Step~1 completes the proof.
\end{proof}

\begin{proof}[Proof of Proposition~\ref{prop:profiles}\textup{(i)}]
Let \(L_j\to\infty\). By Lemma~\ref{lem:infty}, after passing to a subsequence,
\[
 u_{L_j}\longrightarrow V
 \quad\text{strongly in }L^{p+1}_{\loc}(\HH^n)\cap HW^{1,2}_{\loc}(\HH^n),
\]
where \(V\) is a nonzero stable cylindrical weak solution of \eqref{eq:problem},
homogeneous of degree \(-\alpha\). We show that its angular profile
satisfies the hypotheses of Lemma~\ref{lem:poles}\textup{(ii)}.

By cylindrical symmetry and homogeneity, we may write
\[
 V=\rho^{-\alpha}\Phi(\theta)\quad\text{a.e.},\qquad \Phi\not\equiv0.
\]
On the annulus \(A_{1,2}:=\{1<\rho<2\}\),
\eqref{eq:polar-volume}--\eqref{eq:polar-gradient} and Lemma~\ref{lem:infty}
give, for every \(1<\kappa<\kappa_p\),
\[
 \begin{aligned}
 \int_0^\pi s^{n-1}|\Phi|^{\kappa+p}\dd\theta
 &\le C\int_{A_{1,2}}|V|^{\kappa+p}\dd\xi<\infty,\\
 \int_0^\pi s^n|\Phi_\theta|^2\dd\theta
 &\le C\int_{A_{1,2}}|\grad V|^2\dd\xi<\infty.
 \end{aligned}
\]
In particular, since \(s\) is bounded away from zero on compact
subintervals of \((0,\pi)\),
\[
 \Phi\in H^1_{\loc}(0,\pi).
\]

\smallskip
We next derive the angular equation for \(\Phi\).
Test the weak equation for \(V\) with \(\chi(\rho)\varphi(\theta)\),
where \(\varphi\in C_c^\infty(0,\pi)\) and \(\chi\in C_c^\infty(1,2)\)
is chosen so that
\[
 \int_1^2\rho^{Q-3-\alpha}\chi(\rho)\dd\rho=1.
\]
Integration by parts gives
\[
 -\alpha\int_1^2\rho^{Q-2-\alpha}\chi'(\rho)\dd\rho
 =\alpha(Q-2-\alpha).
\]
Using \eqref{eq:polar-volume}--\eqref{eq:polar-gradient} and
\(\alpha p=\alpha+2\), we obtain
\[
 \int_0^\pi s^n
 \left[4\Phi_\theta\varphi_\theta+\alpha(Q-2-\alpha)\Phi\varphi\right]\dd\theta
 =\int_0^\pi s^{n-1}|\Phi|^{p-1}\Phi\varphi\dd\theta.
\]
Thus \(\Phi\) is a weak solution of \eqref{eq:profile}.

\smallskip
It remains to establish regularity at the poles.
Here we use the upper bound \mbox{\(p<\JL(Q-2)\)}.
As in the proof of Corollary~\ref{cor:nonexistence},
\[
 \alpha(\kappa_p+p)=6+\frac{4}{p-1}+4\sqrt{\frac{p}{p-1}}>Q-2=2n.
\]
This also holds for \(n=5\), when \(\JL(Q-2)=\infty\).
Hence we may choose
\begin{equation}\label{eq:exponent}
 1<\kappa<\kappa_p,\qquad \frac{\kappa+p}{p-1}>n.
\end{equation}
The preceding integral estimates then give \eqref{eq:capbound}.
By Lemma~\ref{lem:poles}\textup{(ii)}, \(\Phi\) extends to a regular profile, i.e.,
\[
 \Phi\in C^1([0,\pi]).
\]

\smallskip
Consequently,
\[
 S:=S_\Phi=\rho^{-\alpha}\Phi(\theta)
\]
is a homogeneous solution of \eqref{eq:problem} in \(\HH^n\setminus\{0\}\).
Since \(S=V\) almost everywhere, \(S\) is stable~and
\[
 u_{L_j}\longrightarrow S
 \quad\text{strongly in }L^{p+1}_{\loc}(\HH^n)\cap HW^{1,2}_{\loc}(\HH^n).
\]

Finally, if \(u>0\), then \(\Phi\ge0\).
If \(\Phi(\theta_0)=0\) for some \(\theta_0\in(0,\pi)\), then
\[
 \Phi(\theta_0)=\Phi_\theta(\theta_0)=0,
\]
and ODE uniqueness gives \(\Phi\equiv0\), a contradiction.
Lemma~\ref{lem:poles}\textup{(i)} excludes zeros at the poles.
Hence \(S>0\).
\end{proof}

\subsection{From positive regular profiles to entire solutions}\label{sec:construct}

We approximate \(S_\Phi\) from below by bounded solutions in \(B_1\)
and then rescale them about the origin (see~\cite{BV,CLWY,DDW}).
By stability and strict convexity, these solutions converge to \(S_\Phi\), and hence their supremum norms tend to infinity.
By homogeneity, the rescaled solutions remain bounded~above~by~\(S_\Phi\).

\begin{proof}[Proof of Proposition~\ref{prop:profiles}\textup{(ii)}]
Fix \(p\ge\JL(Q)\) and let \(S_\Phi\) be a positive stable homogeneous
solution of \eqref{eq:problem}. Its angular profile \(\Phi\) is bounded
and hence regular by Lemma~\ref{lem:poles}\textup{(i)}.

\smallskip\noindent\textbf{Step 1. Extension across the origin.}
We first show that \(S_\Phi\) is a stable weak solution of
\eqref{eq:problem} in \(B_1\).

By homogeneity,
\[
 |\grad S_\Phi|\le C\rho^{-1-\alpha},\qquad
 S_\Phi^p\le C\rho^{-2-\alpha}.
\]
Since \(4+2\alpha<Q\) by \eqref{eq:range}, both terms belong to \(L^2(B_1)\).

Take a smooth cutoff \(\chi_\delta\) equal to zero on \(B_\delta\) and to one
outside \(B_{2\delta}\), with
\[
 0\le\chi_\delta\le1,\qquad |\grad\chi_\delta|\le C/\delta.
\]
Then
\[
 \int_{B_1}(1+S_\Phi^2)|\grad\chi_\delta|^2\dd\xi
 \le C\delta^{Q-2-2\alpha}\longrightarrow0.
\]
In particular,
\[
 \chi_\delta S_\Phi\longrightarrow S_\Phi
 \quad\text{in }HW^{1,2}(B_1).
\]

Test \eqref{eq:problem} and \eqref{eq:stability} with \(\chi_\delta\varphi\),
where \(\varphi\in C_c^\infty(B_1)\).
Letting \(\delta\downarrow0\) and using density and Fatou's lemma,
we obtain, for every \(\varphi\in HW^{1,2}_0(B_1)\),
\begin{equation}\label{eq:fullstab}
 \begin{aligned}
 \int_{B_1}\langle\grad S_\Phi,\grad\varphi\rangle\dd\xi
 &=\int_{B_1}S_\Phi^p\varphi\dd\xi,\\
 p\int_{B_1}S_\Phi^{p-1}\varphi^2\dd\xi
 &\le\int_{B_1}|\grad\varphi|^2\dd\xi.
 \end{aligned}
\end{equation}

\smallskip\noindent\textbf{Step 2. Bounded approximation.}
For each \(0<b<1\), we construct a bounded weak solution \(u_b\) of
\[
 \begin{cases}
  -\lap u_b=u_b^p\quad\text{in }B_1,\\
  u_b-bS_\Phi\in HW^{1,2}_0(B_1),
 \end{cases}
\]
satisfying \(0\le u_b\le bS_\Phi\).

Since \(b^p<b\),
\[
 -\lap(bS_\Phi)=bS_\Phi^p\ge(bS_\Phi)^p.
\]
Thus \(bS_\Phi\) is a supersolution. Since \(bS_\Phi\to\infty\)
as \(\rho\to0\), we construct a second supersolution to ensure that
the iterates remain bounded near the origin.

For \(t>0\), set
\[
 G_\delta(t):=(t^{1-p}+\delta)^{-1/(p-1)},\qquad
 0<\delta\|\Phi\|_\infty^{p-1}<b^{1-p}-1.
\]
This choice of \(\delta\) ensures that \(G_\delta(S_\Phi)>bS_\Phi\)
near \(\partial B_1\). Moreover, \(G_\delta\) is concave and satisfies
\[
 0<G_\delta(t)\le\delta^{-1/(p-1)},\qquad
 0<G_\delta'(t)=\left(\frac{G_\delta(t)}{t}\right)^p\le1.
\]
Hence, off the origin,
\[
 -\lap G_\delta(S_\Phi)
 \ge G_\delta'(S_\Phi)S_\Phi^p
 =G_\delta(S_\Phi)^p.
\]
Since \(G_\delta'\le1\), the cutoff argument of Step~1 extends
this inequality to \(B_1\).

\smallskip
We now apply monotone iteration. Starting with \(U_0=0\), solve successively
\[
 \begin{cases}
  -\lap U_{j+1}=U_j^p\quad\text{in }B_1,\\
  U_{j+1}-bS_\Phi\in HW^{1,2}_0(B_1).
 \end{cases}
\]
We claim that
\[
 0\le U_j\le U_{j+1}\le\min\{bS_\Phi,G_\delta(S_\Phi)\}.
\]

We argue by induction. For \(j\ge1\), assume that
\[
 0\le U_{j-1}\le U_j\le\min\{bS_\Phi,G_\delta(S_\Phi)\}.
\]
Then \(0\le U_j^p\le S_\Phi^p\in L^2(B_1)\), which also holds for \(j=0\)
since \(U_0=0\). The horizontal Poincar\'e inequality and the Lax--Milgram
theorem give a unique solution \(U_{j+1}\).

We first show that \(U_{j+1}\ge U_j\). Since \(-\lap U_1=0\) and
\(bS_\Phi\ge0\), comparison with zero gives \(U_1\ge0=U_0\).
For \(j\ge1\), we have
\[
 -\lap(U_{j+1}-U_j)=U_j^p-U_{j-1}^p\ge0,\qquad
 U_{j+1}-U_j\in HW^{1,2}_0(B_1).
\]
Hence \(U_{j+1}\ge U_j\) by the weak comparison principle.

We next establish the two upper bounds. Using
\[
 U_j^p\le b^p S_\Phi^p\le bS_\Phi^p
\]
and testing the difference of the equations with
\((U_{j+1}-bS_\Phi)^+\), we obtain
\[
 U_{j+1}\le bS_\Phi.
\]
Consequently,
\[
 (U_{j+1}-G_\delta(S_\Phi))^+=0\qquad\text{near }\partial B_1.
\]
This positive part is therefore an admissible test.
Since \(U_j^p\le G_\delta(S_\Phi)^p\), comparison gives
\[
 U_{j+1}\le G_\delta(S_\Phi)\le\delta^{-1/(p-1)}.
\]
This completes the induction.

\Needspace{7\baselineskip}
\smallskip
Testing the difference of two iterates and using dominated convergence, we obtain
\[
 \|\grad(U_{j+1}-U_{i+1})\|_{L^2(B_1)}
 \le C\|U_j^p-U_i^p\|_{L^2(B_1)}\longrightarrow0.
\]
Hence
\[
 U_j\longrightarrow u_b\quad\text{in }HW^{1,2}(B_1),
\]
where \(u_b\) solves the above problem and satisfies
\[
 0\le u_b\le\min\{bS_\Phi,G_\delta(S_\Phi)\}.
\]

Comparison at each iteration gives minimality among nonnegative bounded
solutions with the same boundary data and monotonicity in \(b\).
Each \(U_j\) is cylindrical by uniqueness, and so is \(u_b\).

\Needspace{5\baselineskip}
\smallskip\noindent\textbf{Step 3. Convergence to \(S_\Phi\).}
We use the stability of \(S_\Phi\) to show that
\[
 u_b\uparrow S_\Phi\quad\text{a.e. in }B_1\qquad\text{as }b\uparrow1.
\]

By Step~2, \(u_b\) is nondecreasing in \(b\). Hence the limit
\[
 \bar u:=\lim_{b\uparrow1}u_b\le S_\Phi
\]
exists. By dominated convergence,
\[
 \begin{aligned}
 -\lap(u_b-bS_\Phi)
 &=u_b^p-bS_\Phi^p\\
 &\longrightarrow\bar u^p-S_\Phi^p\quad\text{in }L^2(B_1).
 \end{aligned}
\]
The energy estimate in Step~2 therefore yields
\[
 u_b\longrightarrow\bar u\quad\text{in }HW^{1,2}(B_1).
\]
In particular,
\[
 -\lap\bar u=\bar u^p\quad\text{in }B_1,\qquad
 D:=S_\Phi-\bar u\in HW^{1,2}_0(B_1).
\]

We claim that \(D\equiv0\). Suppose, to the contrary, that \(D\not\equiv0\).
Since \(D\ge0\), the set \(\{D>0\}\) has positive measure.
By the strict convexity of \(t\mapsto t^p\),
\[
 S_\Phi^p-\bar u^p<pS_\Phi^{p-1}D\qquad\text{on }\{D>0\}.
\]
Testing the difference of the equations with \(D\) and using
\eqref{eq:fullstab}, we obtain
\begin{equation}\label{eq:convexity}
 \begin{aligned}
 \int_{B_1}|\grad D|^2\dd\xi
 &=\int_{B_1}(S_\Phi^p-\bar u^p)D\dd\xi\\
 &<p\int_{B_1}S_\Phi^{p-1}D^2\dd\xi\\
 &\le\int_{B_1}|\grad D|^2\dd\xi,
 \end{aligned}
\end{equation}
a contradiction. Thus \(\bar u=S_\Phi\), even when \(\lambda_\Phi=0\).

Since \(u_b\uparrow S_\Phi\) and \(S_\Phi\) is unbounded near the origin,
\[
 M_b:=\|u_b\|_{L^\infty(B_1)}\longrightarrow\infty
 \qquad\text{as }b\uparrow1.
\]

\Needspace{6\baselineskip}
\smallskip\noindent\textbf{Step 4. Rescaling.}
We rescale \(u_b\) to obtain a nontrivial entire solution
bounded above~by~\(S_\Phi\). Set
\[
 \varepsilon_b:=M_b^{-1/\alpha},\qquad
 v_b:=\varepsilon_b^\alpha u_b\circ\delta_{\varepsilon_b}.
\]
Since \(\varepsilon_b\to0\), the domains \(B_{1/\varepsilon_b}\)
exhaust \(\HH^n\). By homogeneity of \(S_\Phi\),
\[
 \begin{gathered}
 -\lap v_b=v_b^p\quad\text{in }B_{1/\varepsilon_b},\quad
 0\le v_b\le\min\{1,S_\Phi\},\quad \|v_b\|_\infty=1.
 \end{gathered}
\]

\smallskip
We first establish local compactness. Fix \(R>0\) and take \(b\) close enough to one
that \mbox{\(B_{2R}\subset B_{1/\varepsilon_b}\)}.
Testing with \(\chi^2v_b\), where \(\chi\) is a standard cutoff
for \(B_R\) in \(B_{2R}\), yields
\[
 \int_{B_R}|\grad v_b|^2\dd\xi
 \le C\int_{B_{2R}}\big(v_b^{p+1}+R^{-2}v_b^2\big)\dd\xi
 \le C_R.
\]
Since \(0\le v_b\le1\), Folland's interior estimates~\cite{Folland} yield, in the gauge metric,
\[
 \|v_b\|_{C^{0,\gamma}(B_R)}\le C_R\qquad\text{for some }0<\gamma<1.
\]

By weak compactness and the Arzel\`a--Ascoli theorem, we may extract
a diagonal sequence \(b\uparrow1\) such that
\[
 \begin{aligned}
 v_b&\rightharpoonup u&&\text{in }HW^{1,2}_{\loc}(\HH^n),\\
 v_b&\longrightarrow u&&\text{locally uniformly in }\HH^n.
 \end{aligned}
\]
Passing to the limit, we see that \(u\) is a cylindrical weak solution
of \eqref{eq:problem} satisfying
\[
 0\le u\le S_\Phi\qquad\text{in }\HH^n\setminus\{0\}.
\]

\smallskip
We next show that \(u\not\equiv0\). Since \(\|v_b\|_\infty=1\),
choose \(\xi_b\ne0\) such that \(v_b(\xi_b)>1/2\). Then
\[
 \frac12<v_b(\xi_b)\le\|\Phi\|_\infty\rho(\xi_b)^{-\alpha},
\]
so that
\[
 \rho(\xi_b)\le(2\|\Phi\|_\infty)^{1/\alpha}.
\]
Passing to a further subsequence, we obtain
\[
 \xi_b\longrightarrow\xi_0,\qquad
 u(\xi_0)=\lim_{b\uparrow1}v_b(\xi_b)\ge\frac12.
\]
The weak Harnack inequality and interior regularity now give
\[
 u>0\qquad\text{and}\qquad u\in C^\infty(\HH^n).
\]

\smallskip
Finally, the stability of \(u\) follows from \(u\le S_\Phi\).
Indeed, applying Step~1 on arbitrary balls, we obtain, for every
\(\varphi\in C_c^\infty(\HH^n)\),
\[
 \begin{aligned}[b]
 p\int_{\HH^n}u^{p-1}\varphi^2\dd\xi
 &\le p\int_{\HH^n}S_\Phi^{p-1}\varphi^2\dd\xi\\
 &\le\int_{\HH^n}|\grad\varphi|^2\dd\xi.
 \end{aligned}
 \qedhere
\]
\end{proof}

We now show that the bound \(u\le S_\Phi\) in \textup{(ii)} determines
the blow-down limit of \(u\). The key observation is that two ordered
positive regular profiles must coincide.

\begin{proof}[Proof of Proposition~\ref{prop:profiles}\textup{(iii)}]
Let \((u,S_\Phi)\) be as in \textup{(ii)}.
By homogeneity, for every \(L>0\),
\[
 0<u_L=L^\alpha u\circ\delta_L
 \le L^\alpha S_\Phi\circ\delta_L=S_\Phi
 \qquad\text{in }\HH^n\setminus\{0\}.
\]

Let \(L_j\to\infty\). By \textup{(i)}, after passing to a subsequence,
\[
 u_{L_j}\longrightarrow S_{\widetilde\Phi}
 \quad\text{strongly in }L^{p+1}_{\loc}(\HH^n)\cap HW^{1,2}_{\loc}(\HH^n)
\]
for some positive regular profile \(\widetilde\Phi\).
Since \(S_{\widetilde\Phi}\le S_\Phi\) almost everywhere, continuity gives
\[
 0<\widetilde\Phi\le\Phi\qquad\text{on }[0,\pi].
\]

Multiply \eqref{eq:profile} for \(\Phi\) by \(\widetilde\Phi\) and for
\(\widetilde\Phi\) by \(\Phi\). Subtracting and integrating, we obtain
\[
 \int_0^\pi s^{n-1}\Phi\widetilde\Phi
 \big(\Phi^{p-1}-\widetilde\Phi^{p-1}\big)\dd\theta
 =4\big[s^n(\Phi\widetilde\Phi_\theta
 -\widetilde\Phi\Phi_\theta)\big]_0^\pi=0,
\]
where the boundary term vanishes by regularity at the poles.
The integrand is nonnegative, so \(\widetilde\Phi=\Phi\).

Since every sequence \(L_j\to\infty\) admits such a subsequence,
the full family \(u_L\) converges strongly to \(S_\Phi\) in both spaces
as \(L\to\infty\).
\end{proof}

\section{Stability and the reference profile}\label{sec:spectrum}

In view of Proposition~\ref{prop:profiles}, we have reduced the
existence problem in the range~\eqref{eq:two-exponents} to the study
of regular profiles. In this section we investigate their stability
and construct a reference profile.

In \S\ref{sec:first} we characterize stability by the sign of the
first stability eigenvalue and derive~\eqref{eq:trial}.
In \S\ref{sec:central} we relate the defining conditions~\eqref{eq:reference}
to the second eigenvalue. Finally, in \S\ref{sec:shooting} we construct
a reference profile by shooting from the equator.

Throughout Sections~\ref{sec:spectrum}--\ref{sec:mono}, we assume
\(n\ge5\) and \(\JL(Q)\le p\le\JL(Q-2)\), \mbox{unless otherwise stated.}

Recall that \(s=\sin\theta\), \(\alpha=2/(p-1)\), and
\[
 S_\Phi=\rho^{-\alpha}\Phi(\theta).
\]
A regular profile \(\Phi\in C^1([0,\pi])\) satisfies the angular equation
\[
 -4(s^n\Phi_\theta)_\theta+\alpha(Q-2-\alpha)s^n\Phi
 =s^{n-1}|\Phi|^{p-1}\Phi,\qquad 0<\theta<\pi.
 \tag{\ref{eq:profile}}
\]

The restriction of \(S_\Phi\) to the unit cylinder \(|z|=1\) is given by
\[
 \Psi=s^{\alpha/2}\Phi.
\]
A positive regular profile \(\Phi\) is called a \emph{reference profile} if
\[
 \Phi(\pi-\theta)=\Phi(\theta),\qquad
 \Psi_\theta<0\quad\text{for }\frac{\pi}{2}<\theta<\pi.
 \tag{\ref{eq:reference}}
\]

\subsection{Stability and the first eigenvalue}\label{sec:first}

We first investigate the stability of the homogeneous solution \(S_\Phi\)
associated with a regular profile \(\Phi\).

Dividing \eqref{eq:lambda} by four and using \(Q-2=2n\), we obtain
\[
 \lambda_\Phi=\inf_{0\ne\phi\in C_c^\infty(0,\pi)}
 \frac{\mathcal Q_{\rm stab}[\phi]}
      {\displaystyle\int_0^\pi s^n\phi^2\dd\theta},
\]
where
\[
 \mathcal Q_{\rm stab}[\phi]
 :=\int_0^\pi s^n
 \left[
 \phi_\theta^2+
 \left(\frac{n^2}{4}-\frac{p|\Phi|^{p-1}}{4s}\right)\phi^2
 \right]\dd\theta.
\]

\begin{lemma}\label{lem:hardy}
Let \(\Phi\) be a regular profile. Then \(S_\Phi\) is stable in
\(\HH^n\setminus\{0\}\) if and only if \(\lambda_\Phi\ge0\).
\end{lemma}
\begin{proof}
By Lemma~\ref{lem:invariant}, the stability condition~\eqref{eq:stability}
for \(S_\Phi\) is equivalent to
\[
 p\int_{\HH^n}|S_\Phi|^{p-1}\varphi^2\dd\xi
 \le\int_{\HH^n}|\grad\varphi|^2\dd\xi
\]
for every cylindrical test function \(\varphi\) supported away from the
central axis. Substituting \(|S_\Phi|^{p-1}=\rho^{-2}|\Phi|^{p-1}\)
and using \eqref{eq:polar-volume}--\eqref{eq:polar-gradient}, we rewrite
this inequality as
\[
 0\le\int_0^\infty \rho^{Q-3}\int_0^\pi s^n
 \left[
 \rho^2\varphi_\rho^2+4\varphi_\theta^2
 -\frac{p|\Phi|^{p-1}}s\varphi^2
 \right]\dd\theta\dd\rho.
\]

Since \(\rho^{Q-3}\dd\rho=\rho^{2n}\,d\rho/\rho\), we write
\[
 \varphi=\rho^{-n}\chi(\rho,\theta),
 \qquad \chi\in C_c^\infty((0,\infty)\times(0,\pi)).
\]
Integrating by parts in \(\rho\), we obtain
the equivalent condition
\[
 0\le\int_0^\infty
 \left[
 \frac{\rho^2}{4}\int_0^\pi s^n\chi_\rho^2\dd\theta
 +\mathcal Q_{\rm stab}[\chi(\rho,\cdot)]
 \right]\frac{d\rho}{\rho}.
\]
Thus \(\lambda_\Phi\ge0\) implies stability.

Conversely, suppose that \(S_\Phi\) is stable. For
\(\phi\in C_c^\infty(0,\pi)\) and \(0\ne\zeta\in C_c^\infty(\RR)\), take
\[
 \chi(\rho,\theta)=\zeta\left(\frac{\log\rho}{L}\right)\phi(\theta),
 \qquad L>0.
\]
Changing variables \(u=(\log\rho)/L\) and dividing by \(L\), we obtain
\[
 0\le\mathcal Q_{\rm stab}[\phi]\int_{\RR}\zeta^2\dd u
 +\frac1{4L^2}\int_{\RR}|\zeta'|^2\dd u
 \int_0^\pi s^n\phi^2\dd\theta.
\]
Letting \(L\to\infty\) gives \(\mathcal Q_{\rm stab}[\phi]\ge0\),
and hence \(\lambda_\Phi\ge0\).
\end{proof}

\begin{remark}[Two notions of stability]
It is easy to see that \eqref{eq:profile} is the Euler--Lagrange
equation of the angular energy functional
\[
 \begin{aligned}
 \Phi\longmapsto{}&\frac12\int_0^\pi s^n
 \left(\Phi_\theta^2+
 \frac{\alpha(Q-2-\alpha)}4\Phi^2\right)\dd\theta
 -\frac1{4(p+1)}
 \int_0^\pi s^{n-1}|\Phi|^{p+1}\dd\theta .
 \end{aligned}
\]
Its second variation at a regular profile \(\Phi\) is
\[
 \mathcal Q_{\rm ang}[\phi]
 =\int_0^\pi s^n
 \left[
 \phi_\theta^2+
 \left(\frac{\alpha(Q-2-\alpha)}4
 -\frac{p|\Phi|^{p-1}}{4s}\right)\phi^2
 \right]\dd\theta .
\]
Comparing the two quadratic forms and using \(Q-2=2n\), we obtain
\[
 \mathcal Q_{\rm stab}[\phi]
 =\mathcal Q_{\rm ang}[\phi]
 +\frac{(n-\alpha)^2}{4}
 \int_0^\pi s^n\phi^2\dd\theta .
\]
We may use \(\Phi\) itself in both quadratic forms by approximation at the
poles. Indeed, the contribution from differentiating a cutoff on a cap of
radius \(2\delta\) is bounded by
\[
 C\delta^{-2}\int_0^{2\delta}s^n\dd\theta
 \le C\delta^{n-1}\longrightarrow0.
\]
Testing \eqref{eq:profile} with \(\Phi\) and integrating by parts gives
\[
 \int_0^\pi s^{n-1}|\Phi|^{p+1}\dd\theta
 =4\int_0^\pi s^n\Phi_\theta^2\dd\theta
 +\alpha(Q-2-\alpha)
 \int_0^\pi s^n\Phi^2\dd\theta .
\]
Consequently,
\[
 \mathcal Q_{\rm ang}[\Phi]
 =-\frac{p-1}{4}\int_0^\pi s^{n-1}|\Phi|^{p+1}\dd\theta<0.
\]
Thus every regular profile is unstable as an unconstrained critical
point of the angular energy functional, even when the corresponding
homogeneous solution is stable.

Finally, testing \eqref{eq:lambda} with \(\Phi\) gives
\[
 \begin{aligned}
 4\lambda_\Phi
 &\le\frac{4\mathcal Q_{\rm stab}[\Phi]}
 {\displaystyle\int_0^\pi s^n\Phi^2\dd\theta}\\
 &=(n-\alpha)^2
 -(p-1)
 \frac{\displaystyle\int_0^\pi s^{n-1}|\Phi|^{p+1}\dd\theta}
 {\displaystyle\int_0^\pi s^n\Phi^2\dd\theta}\\
 &=\frac{(Q-2)^2}{4}-p\alpha(Q-2-\alpha)
 -4(p-1)
 \frac{\displaystyle\int_0^\pi s^n\Phi_\theta^2\dd\theta}
 {\displaystyle\int_0^\pi s^n\Phi^2\dd\theta}.
 \end{aligned}
\]
This proves \eqref{eq:trial}.
\end{remark}

\subsection{The first two angular eigenvalues}\label{sec:central}

We show that the first eigenvalue associated with \(\mathcal Q_{\rm stab}\)
is simple and admits a positive eigenfunction regular at both poles.
To obtain an upper bound for the second eigenvalue and characterize
equality, we study the nodal intervals of the eigenfunction arising
from central translations.

Recall from \S\ref{sec:angular-energy} that \(\mathcal D\) is the
completion of \(C_c^\infty(0,\pi)\) with respect to the norm
\[
 \|\psi\|_{\mathcal D}^2
 =\int_0^\pi s^n\left(\psi_\theta^2+\psi^2\right)\dd\theta.
\]

\begin{lemma}[The first eigenfunction]\label{lem:mode}
For every regular profile \(\Phi\),
\[
 \lambda_\Phi
 =\inf_{0\ne\psi\in C_c^\infty(0,\pi)}
 \frac{\mathcal Q_{\rm stab}[\psi]}
      {\displaystyle\int_0^\pi s^n\psi^2\dd\theta}
 =\min_{0\ne\psi\in\mathcal D}
 \frac{\mathcal Q_{\rm stab}[\psi]}
      {\displaystyle\int_0^\pi s^n\psi^2\dd\theta}.
\]
Moreover, \(\lambda_\Phi\) is simple and admits an eigenfunction
\(\varphi\in C^1([0,\pi])\) strictly positive on \([0,\pi]\).
\end{lemma}
\begin{proof}
Since \(\Phi\) is bounded, the Cauchy--Schwarz inequality and
\eqref{eq:angular-norm} give, for every \(\psi\in\mathcal D\),
\[
 \begin{aligned}
 \int_0^\pi s^{n-1}|\Phi|^{p-1}\psi^2\dd\theta
 &\le C\left(\int_0^\pi s^{n-2}\psi^2\dd\theta\right)^{1/2}
       \left(\int_0^\pi s^n\psi^2\dd\theta\right)^{1/2}\\
 &\le C\|\psi\|_{\mathcal D}
       \left(\int_0^\pi s^n\psi^2\dd\theta\right)^{1/2}.
 \end{aligned}
\]
Thus \(\mathcal Q_{\rm stab}\) is continuous on \(\mathcal D\).
By density, the infimum in \eqref{eq:lambda} is unchanged when
\(C_c^\infty(0,\pi)\) is replaced by \(\mathcal D\).
Moreover, Young's inequality and \eqref{eq:angular-norm} yield
\begin{equation}\label{eq:ang-coercive}
 \mathcal Q_{\rm stab}[\psi]+C\int_0^\pi s^n\psi^2\dd\theta
 \ge C^{-1}\int_0^\pi\left(s^n\psi_\theta^2+s^{n-2}\psi^2\right)\dd\theta .
\end{equation}

By \eqref{eq:ang-coercive} and the compact embedding in
Lemma~\ref{lem:angular-space}, the direct method gives a minimizer
under the constraint
\[
 \int_0^\pi s^n\psi^2\dd\theta=1.
\]
Taking its absolute value, we obtain a nonnegative minimizer
\(\varphi\) satisfying
\begin{equation}\label{eq:mode-eq}
 (s^n\varphi_\theta)_\theta
 =s^{n-1}\left[\left(\frac{n^2}{4}-\lambda_\Phi\right)s
                  -\frac p4|\Phi|^{p-1}\right]\varphi .
\end{equation}
By standard ODE regularity and uniqueness, \(\varphi\in C^2(0,\pi)\)
and \(\varphi>0\) in \((0,\pi)\).

We next show that every first eigenfunction is a multiple of a regular
solution near \(\theta=0\). As in Step~1 of the proof of Lemma~\ref{lem:poles},
integrating \eqref{eq:mode-eq} twice with
\[
 \varphi_0(0)=1,\qquad
 \lim_{\theta\downarrow0}s^n(\varphi_0)_\theta=0
\]
gives a contraction on \(C[0,\delta]\) for sufficiently small \(\delta>0\).
The resulting solution satisfies
\[
 \lim_{\theta\downarrow0}(\varphi_0)_\theta
 =-\frac{p}{4n}|\Phi(0)|^{p-1}.
\]
Hence \(\varphi_0\in C^1([0,\delta])\).

Let \(\psi\in\mathcal D\) be any other solution of \eqref{eq:mode-eq}.
Multiplying the equations for \(\psi\) and \(\varphi_0\) by
\(\varphi_0\) and \(\psi\), respectively, and subtracting, we obtain
\[
 \Bigl[s^n\bigl(\varphi_0\psi_\theta-\psi(\varphi_0)_\theta\bigr)\Bigr]_\theta
 =\varphi_0(s^n\psi_\theta)_\theta
  -\psi\bigl(s^n(\varphi_0)_\theta\bigr)_\theta=0.
\]
Hence
\[
 s^n\bigl(\varphi_0\psi_\theta-\psi(\varphi_0)_\theta\bigr)=c
\]
for some constant \(c\). Since \(\varphi_0\in C^1([0,\delta])\),
\[
 \int_0^\delta c^2s^{-n}\dd\theta
 \le C\int_0^\delta s^n\left(\psi_\theta^2+\psi^2\right)\dd\theta<\infty.
\]
Since \(s^{-n}\) is not integrable at zero, \(c=0\).
Thus \(\psi\) is a multiple of \(\varphi_0\) near zero.
By ODE uniqueness, \(\lambda_\Phi\) is simple.
In particular, \(\varphi\) extends to a \(C^1\) function at zero
with \(\varphi(0)>0\). The same argument applies at \(\pi\).
\end{proof}

We next consider the explicit eigenvalue arising from central translations.
For fixed \(z\ne0\), recall that
\[
 4t=|z|^2\cot\theta,\qquad
 S_\Phi(z,t)=|z|^{-\alpha}\Psi(\theta).
\]
As \(\theta\) increases from \(0\) to \(\pi\), \(t\) decreases
from \(+\infty\) to \(-\infty\).

\begin{lemma}[Central translations and the second eigenvalue]\label{lem:central}
Let \(\Phi\) be a regular profile and let \(\Psi=s^{\alpha/2}\Phi\)
denote the restriction of \(S_\Phi\) to the unit cylinder \(|z|=1\). Then
\[
 \phi:=s^{1-\alpha/2}\Psi_\theta
\]
is a sign-changing eigenfunction associated with \(\mathcal Q_{\rm stab}\)
in \(L^2((0,\pi),s^n\dd\theta)\), with eigenvalue \((n-2-\alpha)^2/4\).
The second eigenvalue \(\lambda_2(\Phi)\) satisfies
\begin{equation}\label{eq:second}
 \lambda_2(\Phi)
 \le
 \frac{(n-2-\alpha)^2}{4},
\end{equation}
with equality if and only if \(\Psi\) has exactly one critical point in
\((0,\pi)\).

In particular, the inequality is strict if \(\Phi\) changes sign.
If \(\Phi\) is positive and even about the equator, equality holds if and
only if \(\Phi\) is a reference profile.
\end{lemma}
\begin{proof}
By invariance under central translations,
\[
 -\lap(\partial_t S_\Phi)
 =p|S_\Phi|^{p-1}\partial_t S_\Phi.
\]
Since \(\partial_t\theta=-4s/\rho^2\), we have
\begin{equation}\label{eq:central}
 \partial_t S_\Phi=-4\rho^{-\alpha-2}\phi,\qquad
 \phi=s^{1-\alpha/2}\Psi_\theta
 =s\Phi_\theta+\frac{\alpha}{2}\cos\theta\,\Phi.
\end{equation}
Applying \eqref{eq:polar-laplacian} with \(\gamma=\alpha+2\) gives
\begin{equation}\label{eq:central-eq}
 -\frac1{s^n}(s^n\phi_\theta)_\theta
 +\left(\frac{n^2}{4}-\frac{p|\Phi|^{p-1}}{4s}\right)\phi
 =\frac{(n-2-\alpha)^2}{4}\phi.
\end{equation}
By Lemma~\ref{lem:poles}\textup{(i)} and \eqref{eq:central},
\(\phi\in C^1([0,\pi])\). Hence \(\phi\in\mathcal D\) by
Lemma~\ref{lem:angular-space}.

Since \(\Psi\not\equiv0\) vanishes at both endpoints, \(\Psi_\theta\)
and hence \(\phi\) change sign. By Lemma~\ref{lem:mode}, the eigenvalue
in \eqref{eq:central-eq} cannot be the first. Thus
\[
 \lambda_2(\Phi)\le\frac{(n-2-\alpha)^2}{4}.
\]

We next show that equality in \eqref{eq:second} forces \(\phi\) to have
exactly two nodal intervals. Suppose that equality holds and that \(\phi\)
has at least three nodal intervals. Let \(\phi_1,\phi_2\) be its
restrictions to two of them, extended by zero. Choose a nonzero linear
combination
\[
 w=a\phi_1+b\phi_2,\qquad
 \int_0^\pi s^nw\varphi\,\dd\theta=0,
\]
where \(\varphi\) is the first eigenfunction in Lemma~\ref{lem:mode}.
Testing \eqref{eq:central-eq} with \(\phi_1\) and \(\phi_2\) and using
the disjointness of the two intervals, we obtain
\[
 \frac{\mathcal Q_{\rm stab}[w]}{\displaystyle\int_0^\pi s^nw^2\dd\theta}
 =\frac{(n-2-\alpha)^2}{4}
 =\lambda_2(\Phi).
\]
Thus \(w\) is a second eigenfunction. Since \(w\) vanishes identically
on a third nodal interval, uniqueness for \eqref{eq:central-eq} implies
\(w\equiv0\), a contradiction.

Conversely, suppose that \(\phi\) has exactly one interior zero \(\theta_0\).
Since \(\phi\) has a fixed sign on each of \((0,\theta_0)\) and
\((\theta_0,\pi)\), its restriction to either interval is a first
eigenfunction with a Dirichlet condition at \(\theta_0\).
By the min--max principle,
\[
 \lambda_2(\Phi)
 \ge\inf_{\substack{0\ne v\in\mathcal D\\v(\theta_0)=0}}
 \frac{\mathcal Q_{\rm stab}[v]}{\displaystyle\int_0^\pi s^nv^2\dd\theta}
 =\frac{(n-2-\alpha)^2}{4}.
\]
Hence equality holds in \eqref{eq:second}.

By \eqref{eq:central}, the interior zeros of \(\phi\) coincide with the
critical points of \(\Psi\). Thus equality holds in \eqref{eq:second}
if and only if \(\Psi\) has exactly one interior critical point.

If \(\Phi\) changes sign, so does \(\Psi\), which therefore has both
an interior maximum and an interior minimum. If \(\Phi\) is positive
and even about the equator, then \(\Psi_\theta(\pi/2)=0\), and the
equality condition reduces to \eqref{eq:reference}.
\end{proof}

\subsection{Shooting from the equator}\label{sec:shooting}

We now construct a reference profile attaining equality in \eqref{eq:second}.
We use the shooting method with the equatorial value \(\Psi(\pi/2)\)
as the free parameter.
For an initially decreasing solution, either \(\Psi\) or \(\Psi_\theta\) may vanish first in \((\pi/2,\pi)\). The corresponding sets of initial values are disjoint, nonempty and open. By connectedness, some initial value gives \(\Psi>0\) and \(\Psi_\theta<0\) throughout \((\pi/2,\pi)\).

\begin{proposition}[Existence of a reference profile]\label{lem:shoot}
For every \(\JL(Q)\le p\le\JL(Q-2)\), the angular equation
\eqref{eq:profile} admits a reference profile, i.e., a positive regular
profile \(\Phi\) satisfying the symmetry and monotonicity conditions
\eqref{eq:reference}.
\end{proposition}
\begin{proof}
Here and below, set
\[
 \beta:=\frac{n-1}{2},\qquad
 m:=\beta-\frac{\alpha}{2}=\beta-\frac1{p-1}.
\]
For \(\Phi>0\), substituting \(\Phi=s^{-\alpha/2}\Psi\) into
\eqref{eq:profile} gives
\begin{equation}\label{eq:shoot-ode}
 (s^{2m+1}\Psi_\theta)_\theta+
 \frac14s^{2m-1}\Psi(\Psi^{p-1}-A_0^{p-1})=0,
\end{equation}
where \(A_0>0\) is given by
\[
 A_0^{p-1}:=\frac{4(\beta+m)}{p-1}.
\]
For \(A>0\), let \(\Psi_A\) be the solution of \eqref{eq:shoot-ode} with
\[
 \Psi_A(\pi/2)=A,\qquad (\Psi_A)_\theta(\pi/2)=0.
\]
We seek an initial value \(A>0\) such that
\[
 \Psi_A>0,\qquad (\Psi_A)_\theta<0\qquad\text{in }(\pi/2,\pi).
\]

\smallskip\noindent\textbf{Step 1. Two open sets of initial values.}
The constant solution \(\Psi_{A_0}\equiv A_0\) corresponds to the
singular solution \(A_0|z|^{-\alpha}\). By \eqref{eq:shoot-ode},
\[
 (\Psi_A)_{\theta\theta}(\pi/2)=\frac A4(A_0^{p-1}-A^{p-1}).
\]
Hence we need only consider \(A>A_0\).

As long as \(0<\Psi_A\le A\), \eqref{eq:shoot-ode}
bounds \((\Psi_A)_\theta\) on compact subintervals of \([\pi/2,\pi)\).
While \(\Psi_A>A_0\), we have
\[
 \big(s^{2m+1}(\Psi_A)_\theta\big)_\theta<0.
\]
Thus \(s^{2m+1}(\Psi_A)_\theta\) decreases strictly from zero.
Since \(m>0\) by \eqref{eq:range},
\(\int_{\pi/2}^\pi s^{-2m-1}\dd\theta=\infty\).
Hence \(\Psi_A\) crosses \(A_0\) with negative derivative before \(\pi\).

After the crossing, \eqref{eq:shoot-ode} gives
\[
 \big(s^{2m+1}(\Psi_A)_\theta\big)_\theta>0
 \qquad\text{while }0<\Psi_A<A_0.
\]
Thus \(\Psi_A\) decreases while \(s^{2m+1}(\Psi_A)_\theta\) increases
until one of them vanishes or the pole is reached.

Define
\[
 \begin{aligned}
  \mathcal A_1:=\big\{A>A_0:\;\exists\,\theta\in(\pi/2,\pi),\,
   (\Psi_A)_\theta(\theta)=0,\,\Psi_A>0,\,(\Psi_A)_\theta<0\quad\text{in }(\pi/2,\theta)\big\},\\[4pt]
  \mathcal A_2:=\big\{A>A_0:\;\exists\,\theta\in(\pi/2,\pi),\,
   \Psi_A(\theta)=0,\,\Psi_A>0,\quad(\Psi_A)_\theta<0\quad\text{in }(\pi/2,\theta)\big\}.
 \end{aligned}
\]
By uniqueness, \(\Psi_A\) and \((\Psi_A)_\theta\) cannot vanish
simultaneously. Hence
\[
 \mathcal A_1\cap\mathcal A_2=\varnothing.
\]
For \(A\in\mathcal A_1\), we have \(0<\Psi_A(\theta)<A_0\), so
\eqref{eq:shoot-ode} gives \((\Psi_A)_{\theta\theta}(\theta)>0\).
For \(A\in\mathcal A_2\), we have \((\Psi_A)_\theta(\theta)<0\).

To continue solutions through zero, we extend \(t^p\) to \(\mathbb R\)
by \(|t|^{p-1}t\). Since the zeros in both cases are simple, they
persist under small perturbations of the initial value. Hence both
sets are open in \((A_0,\infty)\).

The initial values we seek are precisely those in
\[
 (A_0,\infty)\setminus(\mathcal A_1\cup\mathcal A_2).
\]
By connectedness of \((A_0,\infty)\), it therefore suffices to prove
\[
 \mathcal A_1\ne\varnothing,\qquad \mathcal A_2\ne\varnothing.
\]

\smallskip\noindent\textbf{Step 2. Nonemptiness of \(\mathcal A_1\) and \(\mathcal A_2\).}
For large initial values, we show that
\[
 A\in\mathcal A_2\qquad\text{whenever}\qquad
 2A^{p-1}\ge(p+1)A_0^{p-1}.
\]
Multiplying \eqref{eq:shoot-ode} by \(s^{1-2m}(\Psi_A)_\theta\), we obtain
\begin{equation}\label{eq:shoot-energy}
 \frac{d}{d\theta}\left[
 \frac12s^2(\Psi_A)_\theta^2+\frac{\Psi_A^{p+1}}{4(p+1)}
 -\frac{A_0^{p-1}}8\Psi_A^2\right]
 =-2ms\cos\theta\,(\Psi_A)_\theta^2\ge0.
\end{equation}
Under this assumption, the energy is nonnegative at
\(\pi/2\) and strictly positive at the crossing of \(A_0\).
Thereafter, as long as \(\Psi_A>0\) and \((\Psi_A)_\theta<0\),
\[
 \frac{\Psi_A^{p+1}}{4(p+1)}-\frac{A_0^{p-1}}8\Psi_A^2<0,
 \qquad\text{hence}\qquad -s(\Psi_A)_\theta\ge c>0.
\]
Since \(\int_{\pi/2}^\pi s^{-1}\dd\theta=\infty\), \(\Psi_A\) vanishes
before \(\pi\). Hence \(A\in\mathcal A_2\).

\smallskip
For initial values near \(A_0\), we show that
\[
 (A_0,A_0+\varepsilon)\subset\mathcal A_1
\]
for some \(\varepsilon>0\).
Since \(\Psi_{A_0}\equiv A_0\), continuous dependence gives, for every
fixed \(T\in(\pi/2,\pi)\),
\[
 \Psi_A\longrightarrow A_0\quad\text{uniformly on }[\pi/2,T]
 \qquad\text{as }A\downarrow A_0.
\]
Thus \(\Psi_A>0\) on \([\pi/2,T]\) for \(A\) close to \(A_0\).
Since \((\Psi_A)_\theta<0\) immediately to the right of \(\pi/2\), it suffices
to find \(T\) such that
\[
 (\Psi_A)_\theta(T)>0\qquad\text{for all }A>A_0
 \text{ sufficiently close to }A_0.
\]
As \((\Psi_{A_0})_\theta\equiv0\), this follows if
\[
 \left.\partial_A(\Psi_A)_\theta(T)\right|_{A=A_0}>0.
\]
Set
\[
 Z:=-s^{m+1}\left.\partial_A(\Psi_A)_\theta\right|_{A=A_0}.
\]
Linearizing \eqref{eq:shoot-ode} at \(\Psi\equiv A_0\) and differentiating
in \(\theta\), we obtain
\begin{equation}\label{eq:shoot-variation}
 \begin{gathered}
 (sZ_\theta)_\theta+
 \left[\beta s+(\beta+m-m^2)\frac{\cos^2\theta}{s}\right]Z=0,\\
 Z(\pi/2)=0,\qquad Z_\theta(\pi/2)=\beta+m.
 \end{gathered}
\end{equation}
Since \(Z_\theta(\pi/2)>0\), it suffices to show that \(Z\) changes
sign in \((\pi/2,\pi)\).

\smallskip
By \eqref{eq:range} and the definition of \(\JL(Q-2)\),
\[
 \beta\ge2,\qquad
 \beta+m-m^2=\frac{2n-1}{4}-\left(m-\frac12\right)^2\ge0,
\]
with at least one strict inequality. Hence
\[
 \beta s+(\beta+m-m^2)\frac{\cos^2\theta}{s}>2s
 \qquad\text{in }(\pi/2,\pi).
\]
We compare \eqref{eq:shoot-variation} with
\[
 \big(s(-\cos\theta)_\theta\big)_\theta+2s(-\cos\theta)=0.
\]

Suppose that \(Z\) does not change sign. Then \(Z>0\) in \((\pi/2,\pi)\)
by uniqueness. Subtracting the two equations after cross-multiplication gives
\[
 \begin{aligned}
 &\left[s\cos^2\theta\left(\frac{Z}{-\cos\theta}\right)_\theta\right]_\theta\\
 &\quad=-\left[(\beta-2)s+(\beta+m-m^2)\frac{\cos^2\theta}{s}\right]
 Z(-\cos\theta)<0.
 \end{aligned}
\]
The quantity in brackets on the left vanishes at \(\pi/2\). Hence
\[
 \left(\frac{Z}{-\cos\theta}\right)_\theta\le-\frac c s
 \qquad\text{near }\pi,
\]
contradicting \(Z>0\), since \(\int_{\pi/2}^\pi s^{-1}\dd\theta=\infty\).

\smallskip
Choose \(T\in(\pi/2,\pi)\) with \(Z(T)<0\). By smooth dependence on \(A\),
\[
 \frac{(\Psi_A)_\theta(T)}{A-A_0}\longrightarrow
 -\frac{Z(T)}{(\sin T)^{m+1}}>0
 \qquad\text{as }A\downarrow A_0.
\]
Hence \(A\in\mathcal A_1\) for \(A>A_0\) sufficiently close to \(A_0\).

\smallskip
The disjoint open sets \(\mathcal A_1\) and \(\mathcal A_2\) are thus
both nonempty. Since \((A_0,\infty)\) is connected,
\[
 (A_0,\infty)\setminus(\mathcal A_1\cup\mathcal A_2)\ne\varnothing.
\]
Fix \(A\) in this set and write \(\Psi:=\Psi_A\).
By Step~1, neither \(\Psi\) nor \(\Psi_\theta\) vanishes in \((\pi/2,\pi)\).
Since \(\Psi\) crosses \(A_0\), we obtain
\begin{equation}\label{eq:shoot-limit}
 \Psi>0,\qquad \Psi_\theta<0\quad(\pi/2<\theta<\pi),\qquad
 \lim_{\theta\uparrow\pi}\Psi(\theta)<A_0 .
\end{equation}

\smallskip\noindent\textbf{Step 3. Regularity at the poles.}
By Lemma~\ref{lem:poles}\textup{(i)}, it suffices to show that
\(\Phi=s^{-\alpha/2}\Psi\) is bounded near \(\pi\).

We first show that
\[
 \lim_{\theta\uparrow\pi}s^n\Phi_\theta(\theta)=0.
\]
Indeed, by \eqref{eq:profile} and \eqref{eq:shoot-limit},
\[
 -4(s^n\Phi_\theta)_\theta
 =s^{\beta+m-1}\big[\Psi^p-\alpha(Q-2-\alpha)s^2\Psi\big]
 =O(s^{\beta+m-1}).
\]
Since \(\beta+m>0\), \(s^n\Phi_\theta\) has a finite limit at \(\pi\).
If this limit were nonzero, we would have \(|\Phi|\asymp s^{1-n}\),
contrary to \(\Phi=O(s^{-\alpha/2})=o(s^{1-n})\) by \eqref{eq:range}.

Integrating from \(\theta\) to \(\pi\) and using
\(\Psi(v)\le\Psi(\theta)\) and \(-\cos v\ge-\cos\theta\) for
\(\pi/2<\theta\le v<\pi\), we obtain
\begin{equation}\label{eq:shoot-pole}
 \Phi_\theta\le
 \frac{\Psi^p(\theta)}{4s^n}\int_\theta^\pi\sin^{\beta+m-1}v\dd v
 \le\frac{s^{\beta+m-n}\Psi^p(\theta)}{4(\beta+m)(-\cos\theta)}
 =\frac{\Phi^p}{4(\beta+m)(-\cos\theta)}.
\end{equation}

Suppose that \(\Phi\) is unbounded near \(\pi\). Choose
\(\theta_j\uparrow\pi\) such that \(\Phi(\theta_j)\to\infty\).
By \eqref{eq:shoot-pole},
\[
 (\Phi^{1-p})_\theta
 \ge-\frac{p-1}{4(\beta+m)(-\cos\theta)}
 =-\frac{A_0^{1-p}}{-\cos\theta}.
\]
Integrating from \(\theta\) to \(\theta_j\), we obtain
\[
 \Phi^{1-p}(\theta)\le\Phi^{1-p}(\theta_j)
 +A_0^{1-p}\int_\theta^{\theta_j}\frac{\dd v}{-\cos v}.
\]
Letting \(j\to\infty\) and dividing by \(s\), we find
\[
 \Psi^{1-p}(\theta)=\frac{\Phi^{1-p}(\theta)}s
 \le\frac{A_0^{1-p}}s\int_\theta^\pi\frac{\dd v}{-\cos v}
 \longrightarrow A_0^{1-p}\qquad\text{as }\theta\uparrow\pi.
\]
Thus \(\liminf_{\theta\uparrow\pi}\Psi(\theta)\ge A_0\), contradicting
\eqref{eq:shoot-limit}.

Since \(\Phi_\theta(\pi/2)=0\), even reflection about \(\pi/2\) gives
a bounded solution of \eqref{eq:profile}. It therefore extends to a
positive regular profile satisfying \eqref{eq:reference}.
\end{proof}

\Needspace{18\baselineskip}

\section{Monotonicity and nondegeneracy of reference profiles}\label{sec:flux}

We prove even nondegeneracy and local smooth continuation in \(p\)
for the reference profiles constructed in \S\ref{sec:shooting}.
The proof relies on a maximum principle for the derivative of a
relative variation. We shall also use this principle in
Sections~\ref{sec:compare} and~\ref{sec:mono} to prove spectral
comparison and monotonicity, respectively.

Let \(\Phi\) be a positive regular profile. By \eqref{eq:central},
the eigenfunction \(\phi\) arising from central translations satisfies
\[
 (p-1)\frac{\phi}{\Phi}
 =\cos\theta+s\big[\log(\Phi^{p-1})\big]_\theta.
\]
We first estimate the logarithmic derivative of \(\Phi^{p-1}\).

\Needspace{17\baselineskip}
\begin{lemma}[Estimates for the logarithmic derivative]\label{lem:convex}\label{lem:signs}
Let \(\Phi\) be a positive regular profile and set
\[
 q:=(p-1)\frac{\Phi_\theta}{\Phi}.
\]
\begin{list}{}{\setlength{\leftmargin}{2em}}
\item[\textup{(i)}] We have
\begin{equation}\label{eq:convex}
 q_\theta>\frac12(1+q^2)\qquad\text{in }(0,\pi).
\end{equation}
If \(\Phi\) is a reference profile, then
\begin{equation}\label{eq:q-upper}
 q_\theta<1+q^2\qquad\text{in }(0,\pi).
\end{equation}
\item[\textup{(ii)}] If \(\Phi\) is a reference profile, then on \((\pi/2,\pi)\),
\begin{equation}\label{eq:ghalf}
 q>0,\qquad
 \cos\theta<(p-1)\frac{\phi}{\Phi}<0,\qquad
 \left(\frac{\phi}{\Phi}\right)_\theta<0
\end{equation}
and
\begin{equation}\label{eq:gratio}
 \left(\frac{s(1+q^2)}{\Phi^{p-1}}\right)_\theta<0.
\end{equation}
\end{list}
\end{lemma}
\begin{proof}
\textup{(i)} In terms of \(q\), the angular equation~\eqref{eq:profile} reads
\begin{equation}\label{eq:q-first}
 sq_\theta+n\cos\theta\,q+\frac{s}{p-1}(1+q^2)
 =ns-\frac{p-1}{4}\Phi^{p-1}.
\end{equation}
Differentiating \eqref{eq:q-first} and eliminating \(\Phi^{p-1}\), we obtain
\[
 q_{\theta\theta}
 +\left((n+1)\cot\theta+\frac{3-p}{p-1}q\right)q_\theta
 =\left(\left(n-\frac1{p-1}\right)\cot\theta
 +\frac{q}{p-1}\right)(1+q^2).
\]
Recalling that \(m=(n-1)/2-1/(p-1)>0\), we deduce that
\begin{equation}\label{eq:q-balance}
 \left[s^{n+1}\Phi^2
 \left(q_\theta-\frac{1+q^2}{2}\right)\right]_\theta
 =ms^n\cos\theta\,\Phi^2(1+q^2)
\end{equation}
By Lemma~\ref{lem:poles}\textup{(i)}, the expression in square brackets
vanishes at both poles. Since it increases on \((0,\pi/2)\) and decreases
on \((\pi/2,\pi)\), \eqref{eq:convex} follows.

\Needspace{6\baselineskip}
Using \(\Psi=s^{\alpha/2}\Phi\), we obtain similarly
\begin{equation}\label{eq:psi-balance}
 \left[s^{n+1}\Phi^{p+1}(1+q^2-q_\theta)\right]_\theta
 =ps^{n+1}\Phi^{p+1}\frac{\Psi_\theta}{\Psi}(1+q^2).
\end{equation}
If \(\Phi\) is a reference profile, \(\Psi_\theta\) has the sign of
\(\cos\theta\) by \eqref{eq:reference}. The same argument gives
\eqref{eq:q-upper}.

\Needspace{9\baselineskip}
\smallskip\noindent\textup{(ii)} By symmetry and \eqref{eq:convex},
\[
 q(\pi/2)=0,\qquad q_\theta>0\quad\text{in }(0,\pi).
\]
Thus \(q>0\) in \((\pi/2,\pi)\). By \eqref{eq:central} and
\eqref{eq:reference},
\[
 \cos\theta<(p-1)\frac{\phi}{\Phi}
 =\cos\theta+sq=(p-1)s\frac{\Psi_\theta}{\Psi}<0.
\]
It follows from \eqref{eq:q-upper} that
\[
 (p-1)\left(\frac{\phi}{\Phi}\right)_\theta
 =q(\cos\theta+sq)-s(1+q^2-q_\theta)<0
\]
and
\[
 \left(\log\frac{s(1+q^2)}{\Phi^{p-1}}\right)_\theta
 =\cot\theta+\frac{2qq_\theta}{1+q^2}-q
 <\cot\theta+q<0.\qedhere
\]
\end{proof}

\Needspace{20\baselineskip}
Writing a solution of the linearized angular equation as \(\Phi w\),
we obtain \eqref{eq:relative} below with \(f=0\). For the inhomogeneous
equation, we compare \(w_\theta\) with the derivative of an explicit
solution corresponding to \(f=4p(\phi/\Phi)^2\).

\begin{lemma}[Monotonicity of relative variations]\label{cor:relative}
Let \(\Phi\) be a reference profile and let \(f\in C^1([\pi/2,\pi))\)
be bounded. Suppose that \(w\) is a bounded solution of
\begin{equation}\label{eq:relative}
 -4(s^n\Phi^2w_\theta)_\theta
 =(p-1)s^{n-1}\Phi^{p+1}(w+f)
 \qquad\text{in }(\pi/2,\pi)
\end{equation}
with \(w_\theta(\pi/2)=0\). Then \(w_\theta=O(1)\) as \(\theta\to\pi\).
Moreover,
\begin{list}{}{\setlength{\leftmargin}{2em}}
\item[\textup{(i)}] If \(f_\theta>0\) in \((\pi/2,\pi)\), then
\(w_\theta>0\) there.
\item[\textup{(ii)}] If \(f\equiv0\), then \(w\equiv0\).
\end{list}
\end{lemma}
\begin{proof}
Since \(w\) and \(f\) are bounded, \eqref{eq:relative} gives
\[
 (s^n\Phi^2w_\theta)_\theta=O(s^{n-1})
 \qquad\text{as }\theta\to\pi.
\]
Hence \(s^n\Phi^2w_\theta\) has a finite limit at \(\pi\).
If this limit were nonzero, \(w_\theta\) would have a fixed sign
near \(\pi\) and \(|w_\theta|\asymp s^{-n}\), contrary to the
boundedness of \(w\). Integrating \eqref{eq:relative} from \(\theta\)
to \(\pi\), we obtain
\[
 s^n\Phi^2w_\theta
 =\frac{p-1}{4}\int_\theta^\pi
 (\sin t)^{n-1}\Phi^{p+1}(t)\big(w(t)+f(t)\big)\dd t
 =O(s^n).
\]
Since \(\Phi(\pi)>0\), it follows that \(w_\theta=O(1)\).

\Needspace{10\baselineskip}
\smallskip\noindent\textbf{Step 1. An explicit comparison solution.}
We seek a solution of \eqref{eq:relative} for which both
\(w_\theta\) and \(f_\theta\) are positive. Recall from
\eqref{eq:shoot-ode} that
\[
 (s^{2m+1}\Psi_\theta)_\theta
 =\frac14s^{2m-1}\Psi\left(A_0^{p-1}-\Psi^{p-1}\right),
 \qquad A_0^{p-1}=\frac{4(\beta+m)}{p-1}.
\]
Set
\[
 w_0:=A_0^{p-1}-\Psi^{p-1},\qquad
 f_0:=4p\left(\frac{\phi}{\Phi}\right)^2.
\]
By \eqref{eq:central} and the definition of \(\Psi\),
\[
 s^n\Phi^2=s^{2m+1}\Psi^2,\qquad
  \frac{\phi}{\Phi}=s\frac{\Psi_\theta}{\Psi}.
\]
It follows that
\[
 \begin{aligned}
 -4\big(s^n\Phi^2(w_0)_\theta\big)_\theta=&4(p-1)\big(s^{2m+1}\Psi^p\Psi_\theta\big)_\theta\\
 &=(p-1)s^{2m-1}\Psi^{p+1}
 \left[w_0+4p\left(s\frac{\Psi_\theta}{\Psi}\right)^2\right]\\
 &=(p-1)s^{n-1}\Phi^{p+1}(w_0+f_0).
 \end{aligned}
\]
Thus \(w_0\) solves \eqref{eq:relative} with \(f=f_0\).
Since \(\Psi^{p-1}=s\Phi^{p-1}\) and \(\phi/\Phi\in C^1([0,\pi])\),
both \(w_0\) and \(f_0\) belong to \(C^1([0,\pi])\). By symmetry,
\((w_0)_\theta(\pi/2)=0\).
Moreover, by \eqref{eq:reference} and Lemma~\ref{lem:signs}\textup{(ii)},
\[
 (w_0)_\theta>0,\qquad
 (f_0)_\theta=8p\frac{\phi}{\Phi}
 \left(\frac{\phi}{\Phi}\right)_\theta>0
 \qquad\text{in }(\pi/2,\pi).
\]

\Needspace{12\baselineskip}
\smallskip\noindent\textbf{Step 2. Comparison of the derivatives.}
We first show that \(f_\theta\ge0\) implies \(w_\theta\ge0\).
Assume that \(f_\theta\ge0\) and that \(w_\theta\) is negative somewhere.
Let \((a,b)\) be a connected component of \(\{w_\theta<0\}\).
By \eqref{eq:relative},
\[
 \begin{aligned}
 a>\pi/2&\quad\Longrightarrow\quad
 w_\theta(a)=0,\quad w_{\theta\theta}(a)\le0
 \quad\Longrightarrow\quad w(a)+f(a)\ge0,\\
 b<\pi&\quad\Longrightarrow\quad
 w_\theta(b)=0,\quad w_{\theta\theta}(b)\ge0
 \quad\Longrightarrow\quad w(b)+f(b)\le0.
 \end{aligned}
\]
At the equator both \(w_\theta\) and \((w_0)_\theta\) vanish, and
at the pole both are bounded.

\Needspace{9\baselineskip}
Multiplying \eqref{eq:relative} for \(w_0\) and \(w\) by \(w+f\)
and \(w_0+f_0\), respectively, subtracting and integrating by parts
on \((a,b)\), we obtain
\[
 \begin{aligned}
 0&\ge\left[s^n\Phi^2
 \big((w_0)_\theta(w+f)-w_\theta(w_0+f_0)\big)\right]_a^b\\
 &=\int_a^b s^n\Phi^2
 \big((w_0)_\theta f_\theta-w_\theta(f_0)_\theta\big)\dd\theta>0,
 \end{aligned}
\]
a contradiction. Thus \(w_\theta\ge0\) in \((\pi/2,\pi)\).

\Needspace{9\baselineskip}
\smallskip\noindent If \(f_\theta>0\), then \(w+f\) is strictly increasing.
Integrating \eqref{eq:relative} gives
\[
  \int_{\pi/2}^\pi s^{n-1}\Phi^{p+1}(w+f)\dd\theta=0.
\]
Hence \(w+f\) changes sign exactly once, from negative to positive.
By \eqref{eq:relative}, \(s^n\Phi^2w_\theta\) first increases and then
decreases. As it vanishes at both endpoints,
\[
 w_\theta>0\qquad\text{in }(\pi/2,\pi).
\]

Finally, if \(f\equiv0\), applying the preceding comparison to both
\(w\) and \(-w\) gives \(w_\theta\equiv0\).
Equation \eqref{eq:relative} then yields \(w\equiv0\).
\end{proof}

\Needspace{15\baselineskip}
To continue a reference profile \(\Phi\) in \(p\), we prescribe
its value at the pole and impose the Neumann condition at the
equator. The required nondegeneracy follows by applying
Lemma~\ref{cor:relative}\textup{(ii)} to \(v/\Phi\), where \(v\)
satisfies the linearized angular equation
\begin{equation}\label{eq:linearization}
 -4(s^nv_\theta)_\theta
 +\alpha(Q-2-\alpha)s^nv
 =p s^{n-1}\Phi^{p-1}v.
\end{equation}

\begin{proposition}[Even nondegeneracy and local continuation]\label{prop:continue}
Let \(\JL(Q)\le p\le\JL(Q-2)\) and let \(\Phi\) be a reference profile at \(p\).
Then the following statements hold.
\begin{list}{}{\setlength{\leftmargin}{2em}}
\item[\textup{(i)}] The only solution \(v\in C^1([0,\pi])\cap C^2((0,\pi))\)
of \eqref{eq:linearization} that is even about the equator is \(v\equiv0\).
\item[\textup{(ii)}] The reference profiles near \((p,\Phi)\) form a unique
smooth family in \(C^1([0,\pi])\) parametrized by the exponent.
\end{list}
\end{proposition}
\begin{proof}
\textbf{Step 1. Even nondegeneracy.}
For an even solution \(v\) as in \textup{(i)}, multiplying
\eqref{eq:linearization} by \(\Phi\) and subtracting \(v\) times
\eqref{eq:profile} gives
\[
 -4\left[s^n\Phi^2\left(\frac v\Phi\right)_\theta\right]_\theta
 =(p-1)s^{n-1}\Phi^{p+1}\frac v\Phi.
\]
Since \(v/\Phi\) is bounded and even about the equator,
Lemma~\ref{cor:relative}\textup{(ii)} gives \(v\equiv0\).

\Needspace{7\baselineskip}
\smallskip\noindent\textbf{Step 2. Local continuation.}
For \(A\) and \(p\) near the pole value and exponent of the given
profile, let \(\Phi(\theta;A,p)\) solve \eqref{eq:profile} with
\[
  \Phi(0;A,p)=A,\qquad
  \lim_{\theta\to0}s^n\Phi_\theta(\theta;A,p)=0.
\]
By \eqref{eq:pole-contract}, the operator \(\cK_A\) in the proof of
Lemma~\ref{lem:poles} is a uniform contraction on a sufficiently
small cap. Since the given profile is positive, \(\cK_A\) is smooth in
its argument and in \((A,p)\) near this fixed point. Smooth dependence
of the fixed point, \eqref{eq:pole} and standard ODE theory show that
the map
\[
 (A,p)\longmapsto\Phi(\cdot;A,p)\in C^1([0,\pi/2])
\]
is smooth.

\Needspace{9\baselineskip}
For even reflection across the equator we require
\begin{equation}\label{eq:shoot-equator}
 \Phi_\theta(\pi/2;A,p)=0.
\end{equation}
At the given profile, \(v=\partial_A\Phi\) satisfies
\eqref{eq:linearization} with \(v(0)=1\). If \(v_\theta(\pi/2)=0\),
its even reflection contradicts Step~1. Thus
\[
  \partial_A\Phi_\theta(\pi/2;A,p)\ne0.
\]
By the implicit function theorem, \eqref{eq:shoot-equator} determines
\(A\) locally as a smooth function of \(p\). Even reflection gives
a unique local family of positive even regular profiles.

\Needspace{13\baselineskip}
\smallskip\noindent\textbf{Step 3. Monotonicity of \(\Psi\).}
By \eqref{eq:central},
\[
 \phi=s^{1-\alpha/2}\Psi_\theta
 =s\Phi_\theta+\frac{\alpha}{2}\cos\theta\,\Phi.
\]
It remains to show that \(\phi<0\) in \((\pi/2,\pi)\) for nearby \(p\).
For the given profile, \eqref{eq:reference} yields
\[
 \phi(\pi/2)=0,\qquad \phi<0\quad\text{in }(\pi/2,\pi),\qquad
 \phi(\pi)=-\frac{\alpha}{2}\Phi(\pi)<0.
\]
Uniqueness for \eqref{eq:central-eq} gives \(\phi_\theta(\pi/2)<0\).

By Step~2 and \eqref{eq:profile}, \(\phi\) depends continuously on
\(p\) in \(C([0,\pi])\) and in \(C^1\) near the equator. Thus for some
\(\delta>0\) and all nearby \(p\),
\[
 \phi_\theta<0\quad\text{on }[\pi/2,\pi/2+\delta],\qquad
 \phi<0\quad\text{on }[\pi/2+\delta,\pi].
\]
Since \(\phi(\pi/2)=0\) by symmetry, \eqref{eq:reference} holds
along the local family.
\end{proof}

\section{Comparison of the lowest eigenvalues}\label{sec:compare}

In \S\ref{sec:spectrum} we constructed a reference profile maximizing
the second stability eigenvalue among all regular profiles at a given
exponent. We now show that the same profile also maximizes the first
stability eigenvalue, whose sign determines stability by
Lemma~\ref{lem:hardy}.

Let \(\Phi\) be a reference profile and \(\widetilde\Phi\) another regular profile at the same exponent. By the angular equations, the integral of \(|\widetilde\Phi|^{p-1}-\Phi^{p-1}\) against \(s^{n-1}\widetilde\Phi^2\) is nonnegative. This suggests using \(\varphi\widetilde\Phi/\Phi\) in the Rayleigh quotient for \(\lambda_{\widetilde\Phi}\), where \(\varphi\) is a first stability eigenfunction associated with \(\Phi\). By means of an auxiliary linear equation, we express the resulting mixed term as an integral of \((\widetilde\Phi/\Phi)_\theta^2\) with a positive weight.

\Needspace{14\baselineskip}
\begin{proposition}[Spectral comparison]\label{prop:comparison}
Fix \(n\ge5\) and \(\JL(Q)\le p\le\JL(Q-2)\).
Let \(\Phi\) be a reference profile at \(p\) and let \(\varphi\) be a
positive first stability eigenfunction associated with \(\Phi\).
For every regular profile \(\widetilde\Phi\) at the same exponent,
\begin{equation}\label{eq:comparison}
 \lambda_\Phi-\lambda_{\widetilde\Phi}
 \ge(p-1)
 \frac{\displaystyle\int_0^\pi s^n\varphi^2
 \left(\frac{\widetilde\Phi}{\Phi}\right)_\theta^2\dd\theta}
 {\displaystyle\int_0^\pi s^n\varphi^2
 \left(\frac{\widetilde\Phi}{\Phi}\right)^2\dd\theta}.
\end{equation}
Equality holds if and only if \(\widetilde\Phi=\pm\Phi\).
\end{proposition}
\begin{proof}
\textbf{Step 1. Choice of the test function.}

Multiplying the angular equation~\eqref{eq:profile} for \(\widetilde\Phi\)
and \(\Phi\) by \(\Phi\) and \(\widetilde\Phi\), respectively, and
subtracting, we obtain
\begin{equation}\label{eq:quotient}
 -4\left[s^n\Phi^2
 \left(\frac{\widetilde\Phi}{\Phi}\right)_\theta\right]_\theta
 =s^{n-1}\Phi\widetilde\Phi
 \left(|\widetilde\Phi|^{p-1}-\Phi^{p-1}\right).
\end{equation}
Multiplying \eqref{eq:quotient} by \(\widetilde\Phi/\Phi\), we obtain
\begin{equation}\label{eq:relative-energy}
 \begin{aligned}
 \frac14s^{n-1}\widetilde\Phi^2
 \left(|\widetilde\Phi|^{p-1}-\Phi^{p-1}\right)=s^n\Phi^2
 \left(\frac{\widetilde\Phi}{\Phi}\right)_\theta^2
 -\left[s^n\Phi\widetilde\Phi
 \left(\frac{\widetilde\Phi}{\Phi}\right)_\theta\right]_\theta.
 \end{aligned}
\end{equation}
Integrating over \((0,\pi)\) gives
\[
 \begin{aligned}
 \frac14\int_0^\pi s^{n-1}\widetilde\Phi^2
 \left(|\widetilde\Phi|^{p-1}-\Phi^{p-1}\right)\dd\theta=\int_0^\pi s^n\Phi^2
 \left(\frac{\widetilde\Phi}{\Phi}\right)_\theta^2\dd\theta\ge0.
 \end{aligned}
\]

\Needspace{11\baselineskip}
Since \(\Phi>0\) on \([0,\pi]\), Lemmas~\ref{lem:angular-space}
and~\ref{lem:mode} give
\[
 \frac{\varphi}{\Phi}\widetilde\Phi,\qquad
 \varphi\left(\frac{\widetilde\Phi}{\Phi}\right)^2
 \in C^1([0,\pi])\subset\mathcal D.
\]
Using the first in the Rayleigh quotient for
\(\lambda_{\widetilde\Phi}\) and testing \eqref{eq:mode-eq} with the second,
we obtain
\[
 \begin{aligned}
 (\lambda_{\widetilde\Phi}-\lambda_\Phi)
 \int_0^\pi& s^n\varphi^2\left(\frac{\widetilde\Phi}{\Phi}\right)^2\dd\theta\\
 &\quad\le\int_0^\pi s^n\varphi^2
 \left(\frac{\widetilde\Phi}{\Phi}\right)_\theta^2\dd\theta-\frac p4\int_0^\pi s^{n-1}\frac{\varphi^2}{\Phi^2}\widetilde\Phi^2
 \left(|\widetilde\Phi|^{p-1}-\Phi^{p-1}\right)\dd\theta.
 \end{aligned}
\]
Multiplying \eqref{eq:relative-energy} by \(\varphi^2/\Phi^2\)
and integrating by parts, we deduce that
\begin{equation}\label{eq:mixed}
 \begin{aligned}
 (\lambda_\Phi-\lambda_{\widetilde\Phi})
 \int_0^\pi s^n\varphi^2\left(\frac{\widetilde\Phi}{\Phi}\right)^2\dd\theta
\ge(p-1)\int_0^\pi s^n\varphi^2
 \left(\frac{\widetilde\Phi}{\Phi}\right)_\theta^2\dd\theta+pI,
 \end{aligned}
\end{equation}
where
\[
 I:=\int_0^\pi s^n\Phi\widetilde\Phi
 \left(\frac{\varphi^2}{\Phi^2}\right)_\theta
 \left(\frac{\widetilde\Phi}{\Phi}\right)_\theta\dd\theta.
\]
To prove \eqref{eq:comparison}, it suffices to show that \(I\ge0\).

\Needspace{12\baselineskip}
\smallskip\noindent\textbf{Step 2. Existence and monotonicity of the auxiliary function.}
We show that the equation
\begin{equation}\label{eq:aux}
 -4(s^n\Phi^2\eta_\theta)_\theta
 =(p-1)s^{n-1}\Phi^{p+1}\left(\eta+\frac{\varphi^2}{\Phi^2}\right)
\end{equation}
admits a unique bounded even solution \(\eta\) and that
\[
 \eta_\theta>0\qquad\text{in }(\pi/2,\pi).
\]
Equation~\eqref{eq:aux} is \eqref{eq:relative} with \(f=\varphi^2/\Phi^2\).
In view of Lemma~\ref{cor:relative}\textup{(i)}, we first show that
\((\varphi/\Phi)_\theta>0\) on \((\pi/2,\pi)\).

By the angular equation \eqref{eq:profile} and the eigenvalue equation
\eqref{eq:mode-eq},
\[
 \begin{aligned}
 \left[s^n\Phi^2
 \left(\frac{\varphi}{\Phi}\right)_\theta\right]_\theta
 =\Phi(s^n\varphi_\theta)_\theta-\varphi(s^n\Phi_\theta)_\theta
 =s^n\Phi\varphi
 \left[\frac{(n-\alpha)^2}{4}-\lambda_\Phi
 -\frac{p-1}{4s}\Phi^{p-1}\right].
 \end{aligned}
\]
Recall from \S\ref{sec:flux} that
\[
 q=(p-1)\frac{\Phi_\theta}{\Phi}.
\]
By Lemma~\ref{lem:signs}\textup{(ii)},
\[
 \left(\log\frac{\Phi^{p-1}}s\right)_\theta
 =q-\cot\theta>0\qquad\text{in }(\pi/2,\pi).
\]
Thus the expression in square brackets is strictly decreasing.

By Lemma~\ref{lem:mode} and the symmetry of \(\Phi\), the first
eigenfunction \(\varphi\) is even about the equator and regular at
both poles. Hence
\[
 s^n\Phi^2\left(\frac{\varphi}{\Phi}\right)_\theta
\]
vanishes at \(\pi/2\) and \(\pi\). The bracket therefore changes sign
exactly once, from positive to negative. It follows that
\[
 \left(\frac{\varphi}{\Phi}\right)_\theta>0,\qquad
 \left(\frac{\varphi^2}{\Phi^2}\right)_\theta>0
 \quad\text{in }(\pi/2,\pi).
\]

\Needspace{8\baselineskip}
For a bounded solution of \eqref{eq:aux}, the quantity
\(s^n\Phi^2\eta_\theta\) has a finite limit at \(\pi\), which must
vanish by boundedness of \(\eta\). Integrating from \(\pi\) gives
\[
 \begin{aligned}
 s^n\Phi^2\eta_\theta
 &=\frac{p-1}{4}\int_\theta^\pi
 (\sin t)^{n-1}\Phi^{p-1}(t)
 \big[\Phi^2(t)\eta(t)+\varphi^2(t)\big]\dd t\\
 &=O(s^n).
 \end{aligned}
\]
In particular, \(\eta_\theta=O(1)\) near \(\pi\).

For each prescribed value of \(\eta(\pi)\), the contraction argument
in the proof of Lemma~\ref{lem:poles} gives a unique local solution,
which extends to the equator by linear ODE theory.

\Needspace{9\baselineskip}
The map
\[
 \eta(\pi)\longmapsto\eta_\theta(\pi/2)
\]
is affine. If its slope were zero, the difference of two solutions
with distinct pole values would contradict
Lemma~\ref{cor:relative}\textup{(ii)}.
Thus there is a unique choice for which
\[
 \eta_\theta(\pi/2)=0.
\]
Even reflection gives the required solution.

Since \((\varphi^2/\Phi^2)_\theta>0\) on \((\pi/2,\pi)\),
Lemma~\ref{cor:relative}\textup{(i)} yields
\[
 \eta_\theta>0\qquad\text{in }(\pi/2,\pi).
\]

\Needspace{13\baselineskip}
\smallskip\noindent\textbf{Step 3. A representation of the mixed term.}
With \(\eta\) as in Step~2, we write
\[
 \begin{aligned}
 I={}&\int_0^\pi s^n\Phi\widetilde\Phi
 \left(\frac{\varphi^2}{\Phi^2}+\eta\right)_\theta
 \left(\frac{\widetilde\Phi}{\Phi}\right)_\theta\dd\theta
 -\int_0^\pi s^n\Phi\widetilde\Phi\,\eta_\theta
 \left(\frac{\widetilde\Phi}{\Phi}\right)_\theta\dd\theta.
 \end{aligned}
\]
Integrating by parts in the first integral and using
\eqref{eq:relative-energy} and \eqref{eq:aux}, we obtain
\[
 \begin{aligned}
 I={}&-\int_0^\pi s^n(\varphi^2+\Phi^2\eta)
 \left(\frac{\widetilde\Phi}{\Phi}\right)_\theta^2\dd\theta\\
 &-\frac1{p-1}\int_0^\pi (s^n\Phi^2\eta_\theta)_\theta
 \left[\left|\frac{\widetilde\Phi}{\Phi}\right|^{p+1}
 -\left(\frac{\widetilde\Phi}{\Phi}\right)^2\right]\dd\theta\\
 &-\int_0^\pi s^n\Phi\widetilde\Phi\,\eta_\theta
 \left(\frac{\widetilde\Phi}{\Phi}\right)_\theta\dd\theta.
 \end{aligned}
\]
For \(t=\widetilde\Phi/\Phi\), we have
\[
 \frac1{p-1}\big(|t|^{p+1}-t^2\big)_\theta
 =t t_\theta+\frac{p+1}{p-1}(|t|^{p-1}t-t)t_\theta.
\]
After integration by parts in the second integral, the contribution
of \(t t_\theta\) cancels the last integral.
Using \eqref{eq:quotient} and \eqref{eq:aux}, we obtain
\[
 \begin{aligned}
 \frac{p-1}{4}I
 =\int_0^\pi\frac{s}{\Phi^{p-1}}
 (s^n\Phi^2\eta_\theta)_\theta
 \left(\frac{\widetilde\Phi}{\Phi}\right)_\theta^2\dd\theta
 -(p+1)\int_0^\pi\frac{s\eta_\theta}{\Phi^{p-1}}
 \left(\frac{\widetilde\Phi}{\Phi}\right)_\theta
 \left[s^n\Phi^2
 \left(\frac{\widetilde\Phi}{\Phi}\right)_\theta\right]_\theta\dd\theta.
 \end{aligned}
\]
\Needspace{9\baselineskip}
\noindent Integrating by parts once more and recalling that
\[
 m=\frac{n-1}{2}-\frac1{p-1},
\]
we obtain
\begin{equation}\label{eq:comp}
 \begin{aligned}
 \frac{p-1}{4}I
 =\int_0^\pi s^{n+1}\Phi^2
 \left[\frac{p+3}{2}
 \left(\frac{\eta_\theta}{\Phi^{p-1}}\right)_\theta
 -m(p-1)\cot\theta\,\frac{\eta_\theta}{\Phi^{p-1}}\right]
 \left(\frac{\widetilde\Phi}{\Phi}\right)_\theta^2\dd\theta.
 \end{aligned}
\end{equation}
All boundary terms vanish by regularity of the profiles and boundedness
of \(\eta_\theta\) at the poles.

\Needspace{10\baselineskip}
\smallskip\noindent\textbf{Step 4. Positivity of the mixed term.}
By Step~2 and symmetry, it suffices to prove that
\begin{equation}\label{eq:aux-signs}
 \left(\frac{\eta_\theta}{\Phi^{p-1}}\right)_\theta>0
 \qquad\text{in }(\pi/2,\pi).
\end{equation}
We rewrite \eqref{eq:aux} as
\[
 -\frac{(s^n\Phi^2\eta_\theta)_\theta}{s^{n-1}\Phi^{p+1}}
 =\frac{p-1}{4}\left(\eta+\frac{\varphi^2}{\Phi^2}\right).
\]
Differentiating and using \eqref{eq:q-first}, we obtain
\[
 \begin{aligned}
 -\left[s^{n+1}\Phi^{p+1}\right.&\left.
 \left(\frac{\eta_\theta}{\Phi^{p-1}}\right)_\theta\right]_\theta\\
 &=s^n\Phi^{p+1}\left\{
 \frac{p-1}{4}\left(\frac{\varphi^2}{\Phi^2}\right)_\theta+
 \left[\frac{s}{p-1}(2q_\theta-1-q^2)
 -2m\cos\theta\,q\right]\frac{\eta_\theta}{\Phi^{p-1}}
 \right\}.
 \end{aligned}
\]
By Lemma~\ref{lem:convex},
\[
 2q_\theta-1-q^2>0,\qquad q>0\quad\text{in }(\pi/2,\pi).
\]
Together with Step~2, these inequalities show that the right-hand
side is strictly positive on \((\pi/2,\pi)\).

Since \eqref{eq:aux} gives
\[
 s^{n+1}\Phi^{p+1}
 \left(\frac{\eta_\theta}{\Phi^{p-1}}\right)_\theta
 =O(s^n)\qquad\text{as }\theta\to\pi,
\]
integration from \(\pi\) yields
\[
 \left(\frac{\eta_\theta}{\Phi^{p-1}}\right)_\theta>0
 \qquad\text{in }(\pi/2,\pi).
\]

Since \(m>0\), the weight in \eqref{eq:comp} is strictly positive
on \((\pi/2,\pi)\) by Step~2 and \eqref{eq:aux-signs}, and hence
on \((0,\pi/2)\) by symmetry. Thus
\[
 I\ge0,
\]
with equality if and only if
\[
 \left(\frac{\widetilde\Phi}{\Phi}\right)_\theta\equiv0.
\]
Combining this with \eqref{eq:mixed} proves \eqref{eq:comparison}.

Equality in \eqref{eq:comparison} forces \(\widetilde\Phi/\Phi\)
to be constant. Since \(\widetilde\Phi\not\equiv0\), equation
\eqref{eq:quotient} gives
\[
 \widetilde\Phi=\pm\Phi.
\]
The converse is immediate.
\end{proof}

\Needspace{6\baselineskip}
\begin{proof}[Proof of Theorem~\ref{thm:profile}\textup{(i)--(ii)}]
Existence follows from Proposition~\ref{lem:shoot}. Applying
Proposition~\ref{prop:comparison} in both orders to two reference
profiles gives equality. Since both profiles are positive, they coincide.

Denote the unique reference profile by \(\Phi_p\).
Proposition~\ref{prop:continue} gives smooth dependence on \(p\), and
Proposition~\ref{prop:comparison} yields \eqref{eq:comparison-intro}.
\end{proof}

\Needspace{10\baselineskip}
We may now characterize the existence of stable cylindrical entire
solutions in terms of
\begin{equation}\label{eq:maximal}
 \lambda(p):=\lambda_{\Phi_p}
 =\max\{\lambda_\Phi:\Phi\text{ is a regular profile at }p\}.
\end{equation}

\begin{corollary}\label{cor:existence}
Let \(n\ge5\) and \(\JL(Q)\le p<\JL(Q-2)\).
Then equation~\eqref{eq:problem} admits a nontrivial stable cylindrical
entire solution if and only if \(\lambda(p)\ge0\).
\end{corollary}
\begin{proof}
If such a solution exists, Proposition~\ref{prop:profiles}\textup{(i)}
gives a stable regular profile \(\widetilde\Phi\).
By Lemma~\ref{lem:hardy} and Proposition~\ref{prop:comparison},
\[
 0\le\lambda_{\widetilde\Phi}\le\lambda_{\Phi_p}=\lambda(p).
\]
Conversely, if \(\lambda(p)\ge0\), the positive reference profile
\(\Phi_p\) is stable by Lemma~\ref{lem:hardy}. Applying
Proposition~\ref{prop:profiles}\textup{(ii)} to \(\Phi_p\) gives a
positive stable cylindrical entire solution.
\end{proof}

\Needspace{12\baselineskip}

\section{Dependence on the exponent}\label{sec:mono}

By Corollary~\ref{cor:existence}, it remains to determine the sign of
\[
 \lambda(p)=\lambda_{\Phi_p}\qquad\text{for }\JL(Q)\le p<\JL(Q-2).
\]
We first prove that \(\lambda'(p)>0\) in the open interval. The endpoint estimates then yield the existence and uniqueness of \(p^*(n)\).

\Needspace{15\baselineskip}
By Lemma~\ref{lem:central}, the derivative of the second stability eigenvalue is positive. To deduce the same conclusion for the first, we compare the integrals of \(-\partial_p(p\Phi_p^{p-1})\) against the squares of the two eigenfunctions with weight \(s^{n-1}\). If this factor changes sign in \((\pi/2,\pi)\), it does so only once. We then normalize the eigenfunctions to have equal absolute values at that point and use the monotonicity of their ratio.

\Needspace{10\baselineskip}
\begin{proposition}[Monotonicity]\label{prop:mono}
Let \(n\ge5\). The first stability eigenvalue \(\lambda(p)=\lambda_{\Phi_p}\)
is continuous for \(\JL(Q)\le p\le\JL(Q-2)\) and satisfies
\[
 \lambda'(p)>0\qquad\text{for }\JL(Q)<p<\JL(Q-2).
\]
\end{proposition}
\begin{proof}
\textbf{Step 1. Variation of the first two eigenvalues.}
By Lemma~\ref{lem:central},
\[
 \lambda_2(\Phi_p)=\frac{(n-2-\alpha)^2}{4},\qquad
 \frac{d}{dp}\lambda_2(\Phi_p)=\frac{n-2-\alpha}{(p-1)^2}>0.
\]

By Proposition~\ref{prop:continue}, \(p\mapsto p\Phi_p^{p-1}\) is smooth
in \(C^1([0,\pi])\). Since
\[
 \int_0^\pi s^{n-1}\psi^2\dd\theta\le C\|\psi\|_{\mathcal D}^2,
\]
the stability quadratic forms depend smoothly on \(p\) on \(\mathcal D\).

By Lemma~\ref{lem:angular-space} and \eqref{eq:ang-coercive},
\[
 \mathcal D\hookrightarrow\hookrightarrow L^2((0,\pi),s^n\dd\theta),
\]
and, locally uniformly in \(p\),
\[
 \mathcal Q_{\rm stab}[\psi]+C\int_0^\pi s^n\psi^2\dd\theta
 \ge C^{-1}\|\psi\|_{\mathcal D}^2.
\]
Thus the shifted solution operators are compact and depend smoothly on \(p\).

By Lemma~\ref{lem:mode} and standard perturbation theory, \(\lambda(p)\)
and the positive first eigenfunction \(\varphi\), normalized by
\[
 \int_0^\pi s^n\varphi^2\dd\theta=1,
\]
depend smoothly on \(p\). In particular, \(\lambda(p)\) is continuous
up to each finite endpoint.

For the second eigenfunction
\[
 \phi=s(\Phi_p)_\theta+\frac{\alpha}{2}\cos\theta\,\Phi_p,
\]
smooth dependence in \(\mathcal D\) follows from
Proposition~\ref{prop:continue} and \eqref{eq:profile}.

\Needspace{10\baselineskip}
Differentiating \eqref{eq:mode-eq} and \eqref{eq:central-eq} with respect
to \(p\) and testing with \(\varphi\) and \(\phi\), respectively,
we obtain by symmetry
\begin{equation}\label{eq:fh}
 4\lambda'(p)\int_{\pi/2}^\pi s^n\varphi^2\dd\theta
 =-\int_{\pi/2}^\pi s^{n-1}\partial_p(p\Phi_p^{p-1})\varphi^2\dd\theta
\end{equation}
and
\begin{equation}\label{eq:positive}
 \begin{aligned}
 &-\int_{\pi/2}^\pi s^{n-1}\partial_p(p\Phi_p^{p-1})\phi^2\dd\theta\\
 &\qquad=\frac{4(n-2-\alpha)}{(p-1)^2}
 \int_{\pi/2}^\pi s^n\phi^2\dd\theta>0.
 \end{aligned}
\end{equation}
Both identities hold for arbitrary normalizations of the eigenfunctions.

It remains to prove that
\[
 -\int_{\pi/2}^\pi s^{n-1}\partial_p(p\Phi_p^{p-1})\varphi^2\dd\theta>0.
\]

\Needspace{9\baselineskip}
\smallskip\noindent\textbf{Step 2. Variation of the potential.}
Since \(p\Phi_p^{p-1}>0\), the sign of \(-\partial_p(p\Phi_p^{p-1})\) is that of \(-\partial_p\log(p\Phi_p^{p-1})\).
We claim that
\begin{equation}\label{eq:potential-variation}
 \left[-\partial_p\log(p\Phi_p^{p-1})\right]_\theta<0
 \qquad\text{in }(\pi/2,\pi).
\end{equation}
Since
\[
 q=(p-1)\frac{(\Phi_p)_\theta}{\Phi_p}
 =\big[\log(p\Phi_p^{p-1})\big]_\theta,
\]
it suffices to prove that
\[
 \partial_p q>0\qquad\text{in }(\pi/2,\pi).
\]

Differentiating \eqref{eq:q-first}, namely,
\[
 sq_\theta+n\cos\theta\,q+\frac{s}{p-1}(1+q^2)
 =ns-\frac{p-1}{4}\Phi_p^{p-1},
\]
with respect to \(p\), we obtain
\[
 \begin{aligned}
 &s(\partial_p q)_\theta+
 \left(n\cos\theta+\frac{2sq}{p-1}\right)\partial_p q\\
 &\qquad=\frac{s(1+q^2)}{(p-1)^2}
 -\frac14\partial_p\big((p-1)\Phi_p^{p-1}\big).
 \end{aligned}
\]
Equivalently,
\[
 \begin{aligned}
 &-4(s^n\Phi_p^2\partial_p q)_\theta=(p-1)s^{n-1}\Phi_p^{p+1}
 \left[\partial_p\log\big((p-1)\Phi_p^{p-1}\big)
 -\frac4{(p-1)^3}\frac{s(1+q^2)}{\Phi_p^{p-1}}\right].
 \end{aligned}
\]

By Proposition~\ref{prop:continue},
\(\partial_p\log((p-1)\Phi_p^{p-1})\) is bounded and even about
the equator. Moreover,
\[
 \left[\partial_p\log\big((p-1)\Phi_p^{p-1}\big)\right]_\theta
 =\partial_p q.
\]
Since Lemma~\ref{lem:signs}\textup{(ii)} gives
\[
 \left(\frac{s(1+q^2)}{\Phi_p^{p-1}}\right)_\theta<0
 \qquad\text{in }(\pi/2,\pi),
\]
Lemma~\ref{cor:relative}\textup{(i)} yields
\[
 \partial_p q>0\qquad\text{in }(\pi/2,\pi),
\]
proving \eqref{eq:potential-variation}.

Consequently, \(-\partial_p(p\Phi_p^{p-1})\) changes sign at most once
on \((\pi/2,\pi)\), and any such change is from positive to negative.

\Needspace{10\baselineskip}
\smallskip\noindent\textbf{Step 3. Comparison of the first two eigenfunctions.}
We claim that
\begin{equation}\label{eq:mode-ratio}
 \left(\frac{\varphi}{|\phi|}\right)_\theta<0
 \qquad\text{in }(\pi/2,\pi).
\end{equation}
By Lemma~\ref{lem:mode} and \eqref{eq:reference},
\[
 \varphi>0,\qquad \phi=s^{1-\alpha/2}\Psi_\theta<0
 \qquad\text{in }(\pi/2,\pi).
\]
Subtracting the eigenvalue equations \eqref{eq:mode-eq} and
\eqref{eq:central-eq} after cross-multiplication, we obtain
\[
 \left[s^n\phi^2\left(\frac{\varphi}{|\phi|}\right)_\theta\right]_\theta
 =\big(\lambda_2(\Phi_p)-\lambda(p)\big)s^n\varphi|\phi|>0.
\]
Since both eigenfunctions are regular at \(\pi\),
\[
 \lim_{\theta\to\pi}s^n\phi^2
 \left(\frac{\varphi}{|\phi|}\right)_\theta=0.
\]
Integration from \(\pi\) proves \eqref{eq:mode-ratio}.

If \(-\partial_p(p\Phi_p^{p-1})\ge0\) throughout \((\pi/2,\pi)\), then
\eqref{eq:fh} and \eqref{eq:positive} immediately give \(\lambda'(p)>0\).

\Needspace{13\baselineskip}
Otherwise, by \eqref{eq:positive} and \eqref{eq:potential-variation},
there exists a unique \(\theta_0\in(\pi/2,\pi)\) such that
\[
 -\partial_p(p\Phi_p^{p-1})
 \begin{cases}
 >0,&\pi/2<\theta<\theta_0,\\
 <0,&\theta_0<\theta<\pi.
 \end{cases}
\]
Rescaling \(\varphi\) so that
\[
 \varphi(\theta_0)=|\phi(\theta_0)|,
\]
we deduce from \eqref{eq:mode-ratio} that
\[
 \varphi^2-\phi^2
 \begin{cases}
 >0,&\pi/2<\theta<\theta_0,\\
 <0,&\theta_0<\theta<\pi.
 \end{cases}
\]
Hence
\[
 -\partial_p(p\Phi_p^{p-1})(\varphi^2-\phi^2)>0
 \qquad\text{in }(\pi/2,\pi)\setminus\{\theta_0\}.
\]

Combining \eqref{eq:fh} and \eqref{eq:positive}, we conclude that
\[
 \begin{aligned}
 4\lambda'(p)\int_{\pi/2}^\pi s^n\varphi^2\dd\theta
 &=-\int_{\pi/2}^\pi s^{n-1}\partial_p(p\Phi_p^{p-1})\varphi^2\dd\theta\\
 &>-\int_{\pi/2}^\pi s^{n-1}\partial_p(p\Phi_p^{p-1})\phi^2\dd\theta\\
 &>0.
 \end{aligned}
\]
This completes the proof.
\end{proof}

\Needspace{14\baselineskip}
It remains to determine the signs of \(\lambda(p)\) at the two endpoints.
Recall that \(\JL(Q-2)\) is finite for \(n\ge6\), whereas
\(\JL(Q-2)=+\infty\) for \(n=5\).
For \(n\ge6\), we use \(\Psi^p\) as a strict supersolution of the transformed eigenvalue equation at \(\lambda=1/4\). The choice of the power \(p\) cancels the potential term, while the identity defining \(\JL(Q-2)\) cancels the constant term. For \(n=5\), we compare the transformed second eigenfunction with \(\cos\theta\) to determine the limiting potential. We then use \eqref{eq:mode-ratio} to show that the limiting solution of the transformed first eigenvalue equation is bounded near the pole.

\begin{proposition}[Endpoint estimates]\label{prop:large}
Let \(n\ge5\). Then
\[
 \lambda(\JL(Q))<0.
\]
Moreover, if \(n\ge6\), then
\[
 \lambda(\JL(Q-2))>\frac14,
\]
whereas if \(n=5\), then
\[
 \lim_{p\to\infty}\lambda(p)=\frac14.
\]
\end{proposition}
\begin{proof}
\textbf{Step 1. The left endpoint.}
Let \(p=\JL(Q)\). Since
\[
 p\alpha(Q-2-\alpha)=\frac{(Q-2)^2}{4},
\]
the angular energy estimate \eqref{eq:trial} gives
\[
 \lambda(p)\le-(p-1)
 \frac{\displaystyle\int_0^\pi s^n|(\Phi_p)_\theta|^2\dd\theta}
 {\displaystyle\int_0^\pi s^n\Phi_p^2\dd\theta}<0,
\]
where the strict inequality follows from the absence of nonzero
constant solutions of \eqref{eq:profile}.

\Needspace{11\baselineskip}
\smallskip\noindent\textbf{Step 2. The right endpoint for \(n\ge6\).}
Let \(p=\JL(Q-2)\). Recall that
\[
 \beta=\frac{n-1}{2},\qquad m=\beta-\frac1{p-1},\qquad
 \Psi=s^{\alpha/2}\Phi_p.
\]
Set
\[
 h:=s^\beta\varphi.
\]
Since
\[
 \frac{n^2}{4}-\beta(\beta+1)=\frac14,\qquad
 s\Phi_p^{p-1}=\Psi^{p-1},
\]
the eigenvalue equation \eqref{eq:mode-eq} becomes
\begin{equation}\label{eq:weighted-mode}
 -s(sh_\theta)_\theta
 +\left(\beta^2-\frac p4\Psi^{p-1}\right)h
 =\left(\lambda(p)-\frac14\right)s^2h.
\end{equation}

We shall show that \(\Psi^p\) is a positive strict supersolution on
\((\pi/2,\pi)\) of the equation obtained by setting the right-hand side of
\eqref{eq:weighted-mode} equal to zero.

Recall from \eqref{eq:shoot-ode} that
\[
 -s(s\Psi_\theta)_\theta
 =2ms\cos\theta\,\Psi_\theta
 -\frac{\beta+m}{p-1}\Psi+\frac14\Psi^p.
\]
Using
\[
 \begin{aligned}
 -s\big(s(\Psi^p)_\theta\big)_\theta
 =-p\Psi^{p-1}s(s\Psi_\theta)_\theta-p(p-1)s^2\Psi^{p-2}\Psi_\theta^2,
 \end{aligned}
\]
and recalling from \eqref{eq:central} that
\[
 \frac{\phi}{\Phi_p}=s\frac{\Psi_\theta}{\Psi},
\]
we obtain
\begin{equation}\label{eq:supersol}
 \begin{aligned}
 -\frac{s\big(s(\Psi^p)_\theta\big)_\theta}{\Psi^p}
 +\beta^2-\frac p4\Psi^{p-1}
 =\beta^2-\frac{p(\beta+m)}{p-1}
 +p\frac{\phi}{\Phi_p}
 \left(2m\cos\theta-(p-1)\frac{\phi}{\Phi_p}\right).
 \end{aligned}
\end{equation}

At \(p=\JL(Q-2)\),
\[
 \beta^2=\frac{(Q-4)^2}{16}
 =\frac{p\alpha(Q-4-\alpha)}4
 =\frac{p(\beta+m)}{p-1}.
\]
Moreover, by Lemma~\ref{lem:signs}\textup{(ii)},
\[
 \cos\theta<(p-1)\frac{\phi}{\Phi_p}<0
 \qquad\text{in }(\pi/2,\pi).
\]
Since \(2m>1\), it follows that
\[
 \frac{\phi}{\Phi_p}
 \left(2m\cos\theta-(p-1)\frac{\phi}{\Phi_p}\right)>0
 \qquad\text{in }(\pi/2,\pi).
\]

Multiplying \eqref{eq:weighted-mode} and \eqref{eq:supersol} by
\(\Psi^p/s\) and \(h\Psi^p/s\), respectively, subtracting and
integrating by parts, we obtain
\[
 \begin{aligned}
 &\left(\lambda(p)-\frac14\right)
 \int_{\pi/2}^\pi sh\Psi^p\dd\theta\\
 &\qquad=p\int_{\pi/2}^\pi\frac{h\Psi^p}{s}
 \frac{\phi}{\Phi_p}
 \left(2m\cos\theta-(p-1)\frac{\phi}{\Phi_p}\right)\dd\theta>0.
 \end{aligned}
\]
The boundary terms vanish by symmetry at the equator and the estimates
\[
 h,\,sh_\theta=O(s^\beta),\qquad
 \Psi^p,\,s(\Psi^p)_\theta=O(s^{p/(p-1)})
 \quad\text{as }\theta\to\pi.
\]
Hence
\[
 \lambda(\JL(Q-2))>\frac14.
\]

\Needspace{10\baselineskip}
\smallskip\noindent\textbf{Step 3. Local convergence of the potential for \(n=5\).}
We claim that
\begin{equation}\label{eq:potential-limit}
 \frac p4\Psi^{p-1}\longrightarrow4
 \quad\text{locally uniformly in }(0,\pi)
 \quad\text{as }p\to\infty.
\end{equation}

Recall from \eqref{eq:central} that
\[
 \phi=s^{1-\alpha/2}\Psi_\theta
 =s(\Phi_p)_\theta+\frac{\alpha}{2}\cos\theta\,\Phi_p.
\]
Since
\[
 \left(\log\left(\frac p4\Psi^{p-1}\right)\right)_\theta
 =\frac{p-1}{s}\frac{\phi}{\Phi_p},
\]
we first show that
\[
 (p-1)\frac{\phi}{\Phi_p}\longrightarrow0
 \quad\text{locally uniformly in }(0,\pi).
\]

In this case,
\[
 \beta=2,\qquad m=2-\frac1{p-1}.
\]
As in Step~2, the second eigenvalue equation \eqref{eq:central-eq} becomes
\[
 -s\left[s(s^2\phi)_\theta\right]_\theta
 +\left(4-\frac p4\Psi^{p-1}\right)s^2\phi
 =m(m-1)s^2(s^2\phi).
\]
We compare this equation with
\[
 -s\big[s(\cos\theta)_\theta\big]_\theta=2s^2\cos\theta.
\]
Multiplying the two equations by \(\cos\theta/s\) and \(s\phi\),
respectively, subtracting and integrating by parts, we obtain
\begin{equation}\label{eq:mode-cosine}
 \int_{\pi/2}^\pi s\phi\cos\theta
 \left[4-\frac p4\Psi^{p-1}
 +\big(2-m(m-1)\big)s^2\right]\dd\theta=0.
\end{equation}
The boundary terms vanish by symmetry at the equator and regularity at the pole.

By \eqref{eq:shoot-ode} and
\[
 \frac{\phi}{\Phi_p}=s\frac{\Psi_\theta}{\Psi},
\]
we have
\begin{equation}\label{eq:profile-mode}
 \frac14\Psi^{p-1}
 =\frac{\beta+m}{p-1}
 -s\left(\frac{\phi}{\Phi_p}\right)_\theta
 -2m\cos\theta\frac{\phi}{\Phi_p}
 -\left(\frac{\phi}{\Phi_p}\right)^2.
\end{equation}
Since
\[
 2-m(m-1)=\frac{p(\beta+m)}{p-1}-4
 =\frac{3p-4}{(p-1)^2},
\]
it follows that
\[
 \begin{aligned}
 &4-\frac p4\Psi^{p-1}+\big(2-m(m-1)\big)s^2\\
 &\quad=p\left[s\left(\frac{\phi}{\Phi_p}\right)_\theta
 +2m\cos\theta\frac{\phi}{\Phi_p}
 +\left(\frac{\phi}{\Phi_p}\right)^2\right]
 -\frac{3p-4}{(p-1)^2}\cos^2\theta.
 \end{aligned}
\]

Moreover, since
\[
 (s^2\Phi_p)_\theta=s\Phi_p\left(m\cos\theta+\frac{\phi}{\Phi_p}\right),
\]
integration by parts gives
\[
 \begin{aligned}
 &\int_{\pi/2}^\pi s^2\phi\cos\theta
 \left(\frac{\phi}{\Phi_p}\right)_\theta\dd\theta\\
 &\quad=\frac12\int_{\pi/2}^\pi s\frac{\phi^2}{\Phi_p}
 \left(s^2-m\cos^2\theta-\frac{\phi}{\Phi_p}\cos\theta\right)\dd\theta.
 \end{aligned}
\]
Substituting into \eqref{eq:mode-cosine}, we obtain
\begin{equation}\label{eq:mode-balance}
 \begin{aligned}
 &\frac p2\int_{\pi/2}^\pi s\frac{\phi^2}{\Phi_p}
 \left(s^2+3m\cos^2\theta+\frac{\phi}{\Phi_p}\cos\theta\right)\dd\theta\\
 &\qquad=\frac{3p-4}{(p-1)^2}
 \int_{\pi/2}^\pi s\phi\cos^3\theta\dd\theta.
 \end{aligned}
\end{equation}

Since \(\phi<0\) on \((\pi/2,\pi)\) and
\[
 s^2+3m\cos^2\theta+\frac{\phi}{\Phi_p}\cos\theta\ge1,
\]
the Cauchy--Schwarz inequality yields
\[
 \int_{\pi/2}^\pi s\frac{\phi^2}{\Phi_p}\dd\theta
 \le\frac{C}{(p-1)^4}\int_{\pi/2}^\pi s\Phi_p\dd\theta.
\]
By Lemma~\ref{lem:signs}\textup{(ii)}, both \(|\phi|/\Phi_p\) and \(\Phi_p\)
are increasing on \((\pi/2,\pi)\). Hence, for every \(\theta\in(\pi/2,\pi)\),
\[
 \begin{aligned}
 \frac{C}{(p-1)^4}\ge\left(\frac{\phi(\theta)}{\Phi_p(\theta)}\right)^2
 \frac{\displaystyle\int_\theta^\pi\sin t\,\Phi_p(t)\dd t}
 {\displaystyle\int_{\pi/2}^\pi\sin t\,\Phi_p(t)\dd t}\ge(1+\cos\theta)\left(\frac{\phi(\theta)}{\Phi_p(\theta)}\right)^2.
 \end{aligned}
\]
By symmetry,
\[
 (p-1)\frac{\phi}{\Phi_p}\longrightarrow0
 \quad\text{locally uniformly in }(0,\pi).
\]

Finally, multiplying \eqref{eq:profile-mode} by \(p\) and integrating
by parts over any fixed interval \([a,b]\subset(0,\pi)\), we obtain
\[
 \frac p4\int_a^b\Psi^{p-1}\dd\theta
 =\frac{p(\beta+m)}{p-1}(b-a)+o(1)
 \longrightarrow4(b-a).
\]
Together with
\[
 \left(\log\left(\frac p4\Psi^{p-1}\right)\right)_\theta
 =\frac{p-1}{s}\frac{\phi}{\Phi_p}
 \longrightarrow0\quad\text{uniformly on }[a,b],
\]
this proves \eqref{eq:potential-limit}.

\Needspace{9\baselineskip}
\smallskip\noindent\textbf{Step 4. The limit of the first eigenvalue for \(n=5\).}
By Proposition~\ref{prop:mono} and Lemma~\ref{lem:central},
\[
 \lambda'(p)>0,\qquad
 \lambda(p)<\lambda_2(\Phi_p)
 =\left(m-\frac12\right)^2\longrightarrow\frac94.
\]
Hence the limit
\[
 \lambda_\infty:=\lim_{p\to\infty}\lambda(p)
\]
exists and is finite.

Recall from Step~2 that \(h=s^2\varphi\) satisfies
\[
 -s(sh_\theta)_\theta
 +\left(4-\frac p4\Psi^{p-1}\right)h
 =\left(\lambda(p)-\frac14\right)s^2h.
\]
Normalize \(h\) so that
\[
 h(\pi/2)=1,\qquad h_\theta(\pi/2)=0.
\]
By \eqref{eq:potential-limit} and continuous dependence for linear ODEs,
\[
 h\longrightarrow h_\infty\quad\text{in }C^1_{\loc}(0,\pi),
\]
where
\begin{equation}\label{eq:limiting-mode}
 \begin{cases}
 -\big(s(h_\infty)_\theta\big)_\theta
 =\left(\lambda_\infty-\dfrac14\right)sh_\infty,\\[2mm]
 h_\infty(\pi/2)=1,\qquad(h_\infty)_\theta(\pi/2)=0.
 \end{cases}
\end{equation}
Since \(h_\infty\ge0\), ODE uniqueness gives \(h_\infty>0\) in \((0,\pi)\).

We next show that \(h_\infty\) is bounded near \(\pi\).
Since \(\phi(\pi/2)=0\) and \(\phi<0\) on \((\pi/2,\pi)\),
ODE uniqueness gives \(\phi_\theta(\pi/2)<0\).
Since \(m(m-1)\to2\), \eqref{eq:potential-limit} and continuous dependence
for the second eigenvalue equation in Step~3 give
\[
 \frac{s^2\phi}{\phi_\theta(\pi/2)}
 \longrightarrow-\cos\theta\quad\text{in }C^1_{\loc}(0,\pi),
\]
since
\[
 -s\big[s(-\cos\theta)_\theta\big]_\theta=2s^2(-\cos\theta),
\]
and
\[
 -\cos(\pi/2)=0,\qquad
 (-\cos\theta)_\theta\big|_{\theta=\pi/2}=1.
\]

By \eqref{eq:mode-ratio},
\[
 \left(\frac{\varphi}{|\phi|}\right)_\theta<0
 \qquad\text{in }(\pi/2,\pi).
\]
Passing to the limit, we deduce that
\[
 \frac{h_\infty}{-\cos\theta}
 =\lim_{p\to\infty}|\phi_\theta(\pi/2)|\frac{\varphi}{|\phi|}
\]
is nonincreasing on \((\pi/2,\pi)\). In particular,
\(h_\infty\) is bounded near \(\pi\).

Integrating \eqref{eq:limiting-mode} from the equator gives
\[
 -s(h_\infty)_\theta
 =\left(\lambda_\infty-\frac14\right)
 \int_{\pi/2}^\theta\sin t\,h_\infty(t)\dd t.
\]
Thus \(s(h_\infty)_\theta\) has a finite limit at \(\pi\), which must
vanish by boundedness of \(h_\infty\) and
\[
 \int_{\pi/2}^\pi\frac{\dd\theta}{\sin\theta}=\infty.
\]
Consequently,
\[
 \left(\lambda_\infty-\frac14\right)
 \int_{\pi/2}^\pi sh_\infty\dd\theta=0.
\]
Since \(h_\infty>0\), we conclude that
\[
 \lim_{p\to\infty}\lambda(p)=\frac14.
\]
This completes the proof.
\end{proof}

\Needspace{10\baselineskip}
\begin{proof}[Proof of Theorem~\ref{thm:profile}\textup{(iii)}]
By Proposition~\ref{prop:mono}, \(\lambda\) is continuous and strictly
increasing for \(\JL(Q)\le p\le\JL(Q-2)\).
Moreover, Proposition~\ref{prop:large} gives
\[
 \lambda(\JL(Q))<0,\qquad
 \lim_{p\uparrow\JL(Q-2)}\lambda(p)\ge\frac14,
\]
where the limit is taken as \(p\to\infty\) if \(n=5\).

Consequently, there exists a unique
\[
 p^*(n)\in\big(\JL(Q),\JL(Q-2)\big)
\]
such that
\[
 \lambda(p^*(n))=0.
\]
This completes the proof.
\end{proof}

\Needspace{12\baselineskip}
To complete the proof of Theorem~\ref{thm:interval}, we consider
solutions independent of the central variable for \(p\ge\JL(Q-2)\).

\begin{lemma}[Solutions independent of the central variable]\label{lem:horizontal}
Let \(p>1\) and let \(v\in C^2(\RR^{2n})\) be a solution of
\[
 -\Delta_zv=|v|^{p-1}v\qquad\text{in }\RR^{2n}.
\]
Then \(u(z,t):=v(z)\) is a stable entire solution of \eqref{eq:problem}
if and only if \(v\) is stable in \(\RR^{2n}\).

Consequently, a nontrivial stable cylindrical entire solution independent
of \(t\) exists if and only if
\[
 p\ge\JL(Q-2).
\]
In this range one may choose a positive solution.
\end{lemma}
\begin{proof}
Clearly,
\[
 \lap u=\Delta_zv.
\]

Suppose first that \(v\) is stable. For any \(\varphi\in C_c^\infty(\HH^n)\)
and \(\varepsilon>0\), set
\[
 \psi_\varepsilon(z):=
 \left(\varepsilon^2+\int_\RR\varphi^2\dd t\right)^{1/2}-\varepsilon.
\]
Then \(\psi_\varepsilon\in C_c^\infty(\RR^{2n})\). Since
\[
 \int_\RR\varphi\varphi_t\dd t=0,
\]
we have
\[
 \begin{aligned}
 (\psi_\varepsilon+\varepsilon)\nabla_z\psi_\varepsilon
 &=\int_\RR\varphi\nabla_z\varphi\dd t\\
 &=\int_\RR\varphi\grad\varphi\dd t.
 \end{aligned}
\]
By the Cauchy--Schwarz inequality,
\[
 |\nabla_z\psi_\varepsilon|^2\le\int_\RR|\grad\varphi|^2\dd t.
\]
The stability of \(v\) gives
\[
 \begin{aligned}
 p\int_{\RR^{2n}}|v|^{p-1}\psi_\varepsilon^2\dd z
 &\le\int_{\RR^{2n}}|\nabla_z\psi_\varepsilon|^2\dd z\\
 &\le\int_{\HH^n}|\grad\varphi|^2\dd\xi.
 \end{aligned}
\]
Letting \(\varepsilon\downarrow0\) yields \eqref{eq:stability}.

Conversely, suppose that \(u\) is stable. Take
\[
 \varphi(z,t)=\psi(z)\chi(t/L),
\]
where
\[
 \psi\in C_c^\infty(\RR^{2n}),\qquad
 \chi\in C_c^\infty(\RR),\qquad
 \int_\RR\chi^2\dd t=1.
\]
Since \(\int_\RR\chi\chi'\dd t=0\), dividing \eqref{eq:stability}
by \(L\) gives
\[
 \begin{aligned}
 p\int_{\RR^{2n}}|v|^{p-1}\psi^2\dd z
 &\le\int_{\RR^{2n}}|\nabla_z\psi|^2\dd z\\
 &\quad+\frac{\|\chi'\|_2^2}{4L^2}\int_{\RR^{2n}}|z|^2\psi^2\dd z.
 \end{aligned}
\]
Letting \(L\to\infty\) proves the stability of \(v\).

The last assertion follows from Farina~\cite[Theorem~1]{Farina},
since \(2n=Q-2\) and \(u\) is cylindrical precisely when \(v\) is radial.
\end{proof}

\Needspace{10\baselineskip}
\begin{proof}[Proof of Theorem~\ref{thm:interval}]
By Theorem~\ref{thm:profile}\textup{(iii)}, \(p^*(n)\) satisfies
\eqref{eq:interval} and
\[
 \lambda(p)
 \begin{cases}
 <0,&\JL(Q)\le p<p^*(n),\\
 =0,&p=p^*(n),\\
 >0,&p^*(n)<p<\JL(Q-2).
 \end{cases}
\]

\smallskip\noindent\textbf{(i) Nonexistence.}
For \(1<p<\JL(Q)\), Corollary~\ref{cor:nonexistence} excludes all
nontrivial stable entire solutions.

For \(\JL(Q)\le p<p^*(n)\), we have \(\lambda(p)<0\).
Hence Corollary~\ref{cor:existence} excludes nontrivial stable
cylindrical entire solutions.

\smallskip\noindent\textbf{(ii) Existence.}
For \(p^*(n)\le p<\JL(Q-2)\), we have
\[
 \lambda_{\Phi_p}=\lambda(p)\ge0.
\]
Thus the positive reference profile \(\Phi_p\) is stable by
Lemma~\ref{lem:hardy}. Applying Proposition~\ref{prop:profiles}\textup{(ii)}
to \(\Phi_p\), we obtain a positive stable cylindrical entire solution of
\eqref{eq:problem}.

Finally, if \(\JL(Q-2)<\infty\), Lemma~\ref{lem:horizontal} gives
such a solution for every \(p\ge\JL(Q-2)\).
\end{proof}

\Needspace{10\baselineskip}
\begin{proof}[Proof of Corollary~\ref{cor:endpoint}]
Let \(p=p^*(n)\). By Theorem~\ref{thm:profile}\textup{(iii)},
\[
 \lambda_{\Phi_p}=\lambda(p)=0.
\]
For any stable regular profile \(\widetilde\Phi\), Lemma~\ref{lem:hardy}
and Theorem~\ref{thm:profile}\textup{(ii)} give
\[
 0\le\lambda_{\widetilde\Phi}\le\lambda_{\Phi_p}=0.
\]
By the equality case in \eqref{eq:comparison-intro},
\[
 \widetilde\Phi=\pm\Phi_p.
\]
Conversely, both \(\Phi_p\) and \(-\Phi_p\) are stable by Lemma~\ref{lem:hardy}.

It remains to show that the sign of the blow-down limit is independent of the subsequence.
Let \(u\) be a nontrivial stable cylindrical entire solution of
\eqref{eq:problem}. By Proposition~\ref{prop:profiles}\textup{(i)},
every sequence \(L_j\to\infty\) admits a subsequence along which
\[
 u_{L_{j_k}}\longrightarrow\pm S_{\Phi_p}
 \quad\text{strongly in }
 L_{\loc}^{p+1}(\HH^n)\cap HW_{\loc}^{1,2}(\HH^n).
\]
In particular,
\[
 \left|\int_{A_{1,2}}u_L\dd\xi\right|
 \longrightarrow\int_{A_{1,2}}S_{\Phi_p}\dd\xi>0
 \qquad\text{as }L\to\infty.
\]
By continuity in \(L\), there exists a unique \(\sigma\in\{-1,1\}\)
such that
\[
 \sigma\int_{A_{1,2}}u_L\dd\xi>0
 \qquad\text{for all sufficiently large }L.
\]
Thus the only possible subsequential limit is \(\sigma S_{\Phi_p}\),
proving \eqref{eq:limit}.

If \(u>0\), then \(\sigma=1\).
\end{proof}

\Needspace{10\baselineskip}
\section*{Declaration of AI use}

The starting point of this work was the author's observation that the
additional angular energy cost on the Heisenberg group leads to
instability at \(p=\JL(Q)\). This observation motivated the author
to pursue the problem with the assistance of AI.

The author proposed the framework in Section~\ref{sec:recovery} relating
stable cylindrical entire solutions to homogeneous profiles through
blow-down and recovery. An AI tool carried out the technical derivations
within this framework.

For Sections~\ref{sec:spectrum}--\ref{sec:mono}, the author formulated
the mathematical problems and suggested several directions for
exploration, but did not prescribe the proof strategies ultimately
adopted. The AI tool proposed the key ideas underlying the proofs,
developed the mathematical arguments, and provided initial drafts of
the proofs.

The author subsequently checked the proofs step by step and substantially
reworked them, reconsidering the proof strategies, the logical dependencies
among the arguments, and the choice of auxiliary quantities. In doing so,
the author uncovered the mathematical connections underlying the various
identities, the spectral comparison, and the monotonicity argument, and
made these connections explicit in the proofs and exposition.

During this stage, the AI tool also assisted with mathematical discussions,
proof checking, editing, and manuscript preparation.

The author takes full responsibility for the mathematical results,
proofs, and the entire content of the manuscript.

\Needspace{16\baselineskip}
\end{document}